\documentclass{article}
\newif\ifjems
\jemsfalse
\IfFileExists{ems-journal-jems.sty}{%
  \IfFileExists{newtxtext.sty}{%
    \IfFileExists{newtxmath.sty}{\jemstrue}{}%
  }{}%
}{}
\ifjems
  \usepackage[journal=JEMS,lang=american]{ems-journal-jems}
\else
  \usepackage[a4paper,textwidth=144mm,textheight=224mm,centering]{geometry}
  \usepackage{amsmath,amssymb,amsthm,booktabs}
  \usepackage{microtype}
  \usepackage[shortlabels]{enumitem}
  \usepackage[hidelinks]{hyperref}
\fi
\numberwithin{equation}{section}
\theoremstyle{plain}
\newtheorem{mainthm}{Theorem}

\newtheorem{theorem}{Theorem}[section]
\newtheorem{lemma}[theorem]{Lemma}
\newtheorem{prop}[theorem]{Proposition}
\newtheorem{cor}[theorem]{Corollary}
\newcommand{\C}{\mathbb C}
\newcommand{\g}{\mathfrak g}
\newcommand{\gl}{\mathfrak{gl}}
\newcommand{\mg}{\gl(m\mathord{\mid}n)}
\newcommand{\p}{\mathfrak p}
\newcommand{\F}{\mathcal F}
\newcommand{\Kalg}{\mathcal K}
\newcommand{\Bset}{\mathcal B}
\newcommand{\CA}{\mathcal C_A}
\newcommand{\HA}{H_{\beta,A}}
\newcommand{\HomA}{\operatorname{Hom}_{\g,A}}
\newcommand{\Homg}{\operatorname{Hom}_{\g}}
\newcommand{\EndA}{\operatorname{End}_{\g,A}}
\newcommand{\Endg}{\operatorname{End}_{\g}}
\newcommand{\val}{\operatorname{ord}_t}
\newcommand{\ind}{\mathbf 1}
\newcommand{\id}{\operatorname{id}}
\DeclareMathOperator{\rad}{rad}
\DeclareMathOperator{\soc}{soc}
\DeclareMathOperator{\im}{im}
\DeclareMathOperator{\diag}{diag}
\DeclareMathOperator{\Span}{span}
\DeclareMathOperator{\mchar}{ch}
\DeclareMathOperator{\rankop}{rank}
\DeclareMathOperator{\supp}{supp}
\newcommand{\cupdiagram}[7]{%
 \begingroup\setlength{\unitlength}{0.0068\linewidth}%
 \begin{picture}(34,32)(0,0)
  \put(3,29){\makebox(0,0){\scriptsize$-1$}}
  \put(12,29){\makebox(0,0){\scriptsize$0$}}
  \put(21,29){\makebox(0,0){\scriptsize$1$}}
  \put(30,29){\makebox(0,0){\scriptsize$2$}}
  \put(3,24){\makebox(0,0){$#1$}}
  \put(12,24){\makebox(0,0){$#2$}}
  \put(21,24){\makebox(0,0){$#3$}}
  \put(30,24){\makebox(0,0){$#4$}}
  \linethickness{#5}\qbezier(3,21)(16.5,1)(30,21)
  \linethickness{#6}\qbezier(12,21)(16.5,11)(21,21)
  \put(16.5,4){\makebox(0,0){\small$#7$}}
 \end{picture}\endgroup}
\hypersetup{pdftitle={Natural Jantzen-type filtrations and radical series of tilting modules for gl(m|n)}}

\begin{document}
\title{Natural Jantzen-type filtrations and radical series\\of tilting modules for \(\mg\)}
\ifjems
\titlemark{Natural Jantzen-type filtrations on tilting modules}
\emsauthor{1}{\givenname{Haibo}\surname{Chen}\mrid{}\zblid{}\orcid{}}{H.~Chen}
\emsauthor{2}{\givenname{Yang}\surname{Chen}\mrid{}\zblid{}\orcid{}}{Y.~Chen}
\emsauthor*{3}{\givenname{Yucai}\surname{Su}\mrid{}\zblid{}\orcid{}}{Y.~Su}
\emsauthor{4}{\givenname{Xiaoqing}\surname{Yue}\mrid{}\zblid{}\orcid{}}{X.~Yue}
\Emsaffil{1}{\pretext{}\department{School of Science}\organisation{Jimei University}
  \rorid{}\address{185 Yinjiang Road, Jimei District}\zip{361021}
  \city{Xiamen, Fujian}\country{China}\posttext{}\affemail{hypo1025@jmu.edu.cn}\furtheremail{}}
\Emsaffil{2}{\pretext{}\department{School of Science}\organisation{Jimei University}
  \rorid{}\address{185 Yinjiang Road, Jimei District}\zip{361021}
  \city{Xiamen, Fujian}\country{China}\posttext{}\affemail{chenyang1729@hotmail.com}\furtheremail{}}
\Emsaffil{3}{\pretext{}\department{School of Science}\organisation{Jimei University}
  \rorid{}\address{185 Yinjiang Road, Jimei District}\zip{361021}
  \city{Xiamen, Fujian}\country{China}\posttext{}\affemail{yucaisu@jmu.edu.cn}\furtheremail{}}
\Emsaffil{4}{\pretext{}\department{School of Mathematical Sciences}
  \organisation{Tongji University}\rorid{}\address{1239 Siping Road}
  \zip{200092}\city{Shanghai}\country{China}\posttext{}\affemail{xiaoqingyue@tongji.edu.cn}\furtheremail{}}
\classification[16G10, 17B35]{17B10}
\else
\author{Haibo Chen$^{1}$, Yang Chen$^{1}$, Yucai Su$^{1,*}$, Xiaoqing Yue$^{2}$\\
\small $^{1}$School of Science, Jimei University, Xiamen, China\\
\small $^{2}$School of Mathematical Sciences, Tongji University, Shanghai, China\\
\small $^{*}$Corresponding author. \texttt{yucaisu@jmu.edu.cn}}
\date{}
\maketitle
\fi
\begin{abstract}
We realize the radical series of every finite-dimensional tilting
module for \(\mg\) with semisimple even restriction by a contravariant
form on a one-parameter deformation. The defining endomorphisms
commute with all morphisms between projective lifts in a block.
We determine the integral endomorphism ring of each lift and the
lattice of maps between two lifts. Each closed circle of the
corresponding diagram contributes one factor
\(\C[[t]][w]/(w^2-tw)\). This description gives a presentation
of the center of the category of projective lifts and identifies
the Andersen filtration on maps from a Kac module with a shift
of the filtration induced by the radical series. We prove a
Jantzen sum formula, give a finite determinant criterion for
equality of filtrations and classify forms on an indecomposable
lift up to equivariant isometry. In positive atypicality \(r\)
the classes realizing the radical series form a smooth rational
variety of dimension \(r2^{r-1}\).
\end{abstract}
\ifjems
\maketitle
\else
\fi

\section{Introduction}\label{sec:intro}

\subsection{A filtration beyond highest weight modules}

Let \(\g=\mg\) and consider finite-dimensional complex modules
whose restriction to \(\gl(m)\oplus\gl(n)\) is semisimple.
For a Kac module the norm of a highest weight vector determines
a contravariant form. Deforming the highest weight and measuring
the orders of vanishing of the normalized form gives the Jantzen
filtration. Frumkin studied these forms and their filtrations
\cite{Fr1,Fr2}. Su and Zhang proved that the resulting filtration
is the radical series and identified the layer multiplicities
by inverse Kazhdan--Lusztig polynomials
\cite[Theorems~3.6 and~3.16]{SZ1}. A typical Kac module is
itself a simple tilting module \cite[proof of Theorem~4.37]{Br},
so in this case the filtration has only one nonzero layer.

Andersen \cite[Section~1.3]{An} introduced a Jantzen-type
filtration on the space \(\operatorname{Hom}(\Delta,T)\) of maps
from a Weyl module \(\Delta\) to a tilting module \(T\).
Soergel \cite[Definition~4.2]{So} gave the corresponding construction
for Verma modules in category \(\mathcal O\).
Here we filter \(T\) itself using a contravariant form on a
one-parameter deformation of \(T\). To our knowledge, this is the
first uniform construction of Jantzen-type filtrations on tilting
modules in this category that recovers their radical series term
by term. More precisely, Theorem~\ref{main:natural} gives
\(J^d T=\rad^d T\) for every such \(T\) and all \(d\geq 0\).

In an atypical block, the highest weight space of an indecomposable
tilting module generates a proper Kac submodule. Fixing the form
on this submodule still leaves considerable freedom.
Already on a four-dimensional
tilting module for \(\gl(1\mid1)\), two forms with identical
restrictions to the highest Kac submodule have the same determinant
order on every weight space and different lists of Smith exponents,
\[
 (0,1,1,2)\qquad\text{and}\qquad (1,1,1,1).
\]
Their first Jantzen steps have dimensions three and four,
respectively. The three-dimensional step is the radical. Section~\ref{sec:rankone} gives both matrices.

The diagram algebra of Brundan and Stroppel provides a grading
in which the radical powers of a projective are the degree
truncations \cite{BS1,BS2,BS4}. We ask how to recover these
submodules from a form on the underlying ungraded representation.
We also ask how to choose the defining operators compatibly on an
entire block and how to distinguish forms that give the same
filtration. The construction below uses only generic highest weights
and a perfect pairing. Its proof uses the grading to identify the
resulting submodules, including the positions of repeated simple
constituents.

\subsection{Integral structure and naturality}

Set \(A=\C[[t]]\), \(F=\C((t))\). Write \(\bar M=M/tM\) and
\(M_F=F\otimes_A M\). We shift the highest weights of the even
types by \(t\) times the trace on the first block. For an
\(A\)-free lift \(M\) and an even contravariant form \(B\) put
\[
 J_B^d\bar M=\im\big(\{v\in M\mid B(v,M)\subseteq t^dA\}
                 \longrightarrow\bar M\big).
\]
All duals and forms use ordinary transpose, as specified in
Section~\ref{sec:projectives}.

Fix an integral block \(\Lambda\) of atypicality \(r\). Its
indecomposable tiltings are projective covers \cite{Br,BS4}.
Write \(P=P(\alpha)=T(\lambda)\) and \(P_A=P_A(\alpha)\) for
the corresponding lift. The diagram of \(\alpha\) has \(r\) cups.
Reversing the endpoints of the cups indexed by \(S\subseteq[r]\)
gives the label \(\alpha^S\), with \(\lambda=\alpha^{[r]}\).
The generic fiber of \(P_A\) is the multiplicity-free sum of the simple
deformed Kac modules \(K_F(\alpha^S)\). Let \(\pi_S\) denote the
corresponding projections and put \(\Bset_r=2^{[r]}\).

\begin{mainthm}\label{main:order}
In the generic scalar coordinates the algebra \(R=\EndA P_A\)
has the presentation
\[
 R\simeq A[z_1,\ldots,z_r]/(z_i^2-tz_i\mid i\in[r]),
 \qquad z_i\longmapsto t\sum_{S\ni i}\pi_S.
\]
Its normalization is \(\widetilde R=A^{\Bset_r}\) and its conductor
is \(t^r\widetilde R\). For a second projective lift set
\(\HA=\HomA(P_A(\beta),P_A)\). Suppose \(\HA\ne0\) and the
diagram \(\underline\beta\,\overline\alpha\) has \(c\) closed
circles. Then \(\HA\) is cyclic over \(R\). In the common
generic coordinates it is free of rank one over the image of \(R\),
which is
\[
 R_c=\bigotimes_{j=1}^{c} A[w_j]/(w_j^2-tw_j).
\]
Here \(w_j\) takes the values \(0,t\) on the two orientations
of the \(j\)-th circle.
\end{mainthm}

The embedding in generic coordinates is essential. For instance,
the orders \(\{(x,y)\in A^2\mid x-y\in t^jA\}\), \(j\ge1\), have
isomorphic special fibers and isomorphic generic fibers. The least
power of \(t\) clearing the denominator of a coordinate projection
is \(t^j\). Theorems~\ref{thm:order} and~\ref{thm:lattice}
resolve this ambiguity by central interpolation and a cyclicity
argument. The radical layer polynomial at \(\beta\) is
\(q^{r-c}(1+q^2)^c\). On the lattice each factor will supply
two Smith exponents differing by two, together with the source
vectors needed to recover the subspaces.

Let \(M\) be a finite sum of projective lifts in \(\Lambda\).
For \(\mu=(a_1,\ldots,a_m\mid b_1,\ldots,b_n)\) put
\(h(\mu)=\sum_i a_i\). Write \(\pi_\mu^M\) for the projection
onto the \(K_F(\mu)\)-isotypic component of \(M_F\).

\begin{mainthm}\label{main:natural}
For \(u\in\C^\times\) the operators
\[
 \Theta_M(u)=t^r\sum_\mu u^{h(\mu)}\pi_\mu^M
\]
preserve \(M\) and satisfy \(f\Theta_M(u)=\Theta_N(u)f\) for
every morphism \(f:M\to N\) in the block of projective lifts.
If \(u\) has infinite order or finite order greater than \(m+n-1\),
then for any perfect symmetric contravariant form \(C_M\) on \(M\)
the form \(B_{M,u}=C_M(\Theta_M(u)\,\cdot,\cdot)\) satisfies
\[
 J_{B_{M,u}}^d\bar M=\rad^d\bar M\qquad(d\ge0).
\]
Every finite-dimensional tilting module with semisimple even
restriction, including those of arbitrary complex highest weight,
admits such a realization by a deformed contravariant form.
\end{mainthm}

The perfect forms may be chosen separately. Naturality belongs to
the operators and the resulting filtrations. Theorem~\ref{thm:naturality}
and Corollary~\ref{cor:complex} prove Theorem~\ref{main:natural}.
Theorem~\ref{thm:center} identifies the center of the category of
projective lifts with the completion of the even enveloping-algebra
center for its actions on finite families of lifts. In positive
atypicality the height formula generally needs this completion.
Corollary~\ref{cor:ordinary-center} gives a second realization
using one ordinary central element on the entire block.

\subsection{Comparison and classification}

For a Kac module \(K(\mu)\), let \(\mathcal A^k_\mu(\bar M)\)
be the filtration on \(\Homg(K(\mu),\bar M)\) obtained from the
order of the composition pairing between maps from \(K_A(\mu)\)
and maps to its contravariant dual, as in \eqref{eq:And-def}.

\begin{mainthm}\label{main:comparison}
For \(M=P_A(\alpha)\) and \(\mu=\alpha^S\) the image ideal of
the composition pairing is \(t^{r-|S|}A\). For every finite sum
of lifts in \(\Lambda\), and every \(k\ge0\),
\[
 \mathcal A^k_\mu(\bar M)=\Homg(K(\mu),\rad^{r+k}\bar M).
\]
On the section \(K(\alpha^S)\) of a Kac flag of \(P\) ordered
by nonincreasing height, the filtration induced by \(\rad^d P\)
is \(\rad^{\max(0,d-|S|)}K(\alpha^S)\).
\end{mainthm}

The two shifts have different sources. The first comes from the
order of a composite of maps between projective lifts. The second
is the degree of a Kac section in a graded flag. We prove these
statements in Theorem~\ref{thm:andersen} and Corollary~\ref{cor:Kac}.

Fix a perfect form \(B_*\) on \(P_A\). Every contravariant form
is \(B_p=B_*(\Psi_p\,\cdot,\cdot)\) with \(\Psi_p=\sum_S p_S\pi_S\)
in \(R\). For \(p_S\ne0\) for all \(S\), Theorem~\ref{thm:sum} gives
\[
 \sum_{d\ge1}\mchar J_{B_p}^dP
   =\sum_S\val(p_S)\mchar K(\alpha^S),\qquad
 \sum_{d\ge1}\mchar\rad^dP=r\mchar P .
\]
Equality of the sums forces \(p=t^rv\) with
\(v\in\widetilde R^\times\). To state the remaining test, restrict
\(a=v(0)\) to the common labels at \(\beta\). Choose names \(0,1\)
for the two orientations of each circle and write \(a(T)\) for the
value with precisely the circles of \(T\) in orientation \(1\).
For \(0\le k\le c\) let \(W_{\beta,k}\) be the span of the functions
\(T\mapsto\ind_{\{I\subseteq T\}}\) with \(|I|\le k\).

\begin{mainthm}\label{main:classes}
The form \(B_p\) realizes the radical series precisely when
\(p=t^rv\), \(v\in\widetilde R^\times\), and the pairing
\[
 (f,g)\longmapsto
 \sum_{T\subseteq[c]}(-1)^{c-|T|}a(T)f(T)g(T)
\]
is nondegenerate on each \(W_{\beta,k}\) for every nonzero
\(\HA\). Two integral forms \(B_p,B_{p'}\), including forms with a generic
kernel, are equivariantly isometric if and only if \(pR=p'R\).
The classes realizing the radical series form a nonempty open
subset of \(\widetilde R^\times/R^\times\). This subset is isomorphic to
\(\mathcal U_\alpha\times\C^{N_r}\), where \(\mathcal U_\alpha\)
is the locus of the preceding tests with \(a_\varnothing=1\) and
\[
 N_r=\sum_{\varnothing\ne E\subseteq[r]}(|E|-1).
\]
This open set has dimension \(\operatorname{length}_A(\widetilde R/R)\),
equal to \(r2^{r-1}\) for \(r>0\) and zero for \(r=0\).
\end{mainthm}

Sections~\ref{sec:criterion} and~\ref{sec:isometry} prove
Theorem~\ref{main:classes}. Complementary minors explain why the
test is invariant under \(a\mapsto a^{-1}\). Higher coefficients
of \(v\) can distinguish isometry classes while leaving every
step unchanged. Section~\ref{sec:examples} illustrates both
phenomena in atypicality two.

\subsection{Relation to earlier work}

K\"ubel \cite{Ku} showed that tilting equivalence in category
\(\mathcal O\) identifies the Andersen filtration on
\(\operatorname{Hom}(\Delta',T)\) with the filtration on
\(\operatorname{Hom}(P,\Delta)\) induced by the Jantzen filtration
of \(\Delta\). Here \(P\) is projective, \(T\) is its image under
tilting equivalence, and \(\Delta,\Delta'\) are the corresponding
Verma modules. In Theorem~\ref{main:comparison} both filtrations
live on \(\Homg(K(\mu),\bar M)\). A map belongs to the \(k\)-th
Andersen step precisely when its image lies in
\(\rad^{r+k}\bar M\).

Soergel's hard Lefschetz argument \cite{So} and Williamson's local Hodge theory \cite{Wi} connect graded
multiplicities and deformed pairings. Here the Lefschetz action
occurs on the reduction of the circle algebra. For the product
forms of Section~\ref{sec:lefschetz}, invertibility of its
Lefschetz maps is equivalent to separation of the two orientations
of every circle. For general parameters the test in
Theorem~\ref{main:classes} is a nondegeneracy condition with no
positivity hypothesis.

Brundan and Stroppel use diagram algebras to study parabolic
category \(\mathcal O\) and representations of the general linear
supergroup \cite{BS3,BS4}. In the latter setting they observe that
the multiplicity-free Kac flag suggests a deformation argument for
commutativity of the endomorphism algebra \cite[p.~377]{BS4}. For background on the latter
see Cheng and Wang \cite{CW}. Related diagram counts for projective
Hom spaces in the orthosymplectic case occur in \cite{ES}.
The relation \(w^2=tw\) also belongs to the theory of Frobenius
extensions \cite{Kh}. Ehrig, Stroppel and Tubbenhauer
\cite{EST} construct parameter-dependent arc algebras, while
Barmeier and Wang \cite{BW} study \(A_\infty\)-deformations of
extended arc algebras. Our question concerns the integral lattices inside
the specific generic representations obtained by shifting even
weights. In particular, we compute the orders of compositions
between three lifts in Corollary~\ref{cor:triple}. The description
of the center in \eqref{eq:center} can be compared with the study
of centers of graded deformations of standard Koszul algebras
in \cite{BLPPW}.

\begin{center}
\small
\begin{tabular}{@{}ll@{}}
\toprule
Notation & Meaning\\
\midrule
\(S\in\Bset_r,\ \alpha^S\) & Reversed cups and the resulting label\\
\(h(\mu),\ |S|\) & Weight height and degree shift of a section\\
\(R,\ \widetilde R\) & Integral endomorphisms and their normalization\\
\(H_\beta,\ \HA\) & Maps from the cover at \(\beta\) and their lifts\\
\(c_\beta,\ T\in\Bset_{c_\beta}\) & Number of circles and an orientation choice\\
\(p_S,\ v_S,\ a_S\) & Spectral scalar, unit part and leading coefficient\\
\bottomrule
\end{tabular}
\end{center}

\section{Deformed projectives and weight diagrams}\label{sec:projectives}

\subsection{The deformation and the filtration}

Let \(\g=\mg\) over \(\C\), with \(m,n\ge1\), the upper triangular
Borel and the grading \(\g=\g_{-1}\oplus\g_0\oplus\g_1\).
Here \(\g_0=\gl(m)\oplus\gl(n)\), and \(\g_1,\g_{-1}\) are the
upper right and lower left odd blocks. Put \(\p=\g_0\oplus\g_1\).
We first work in the integral category \(\F\) of \cite[Section~1]{BS4}.
Its objects are finite-dimensional, semisimple over \(\g_0\), and the
weight space of \(\mu=(a_1,\ldots,a_m\mid b_1,\ldots,b_n)\) has
parity \(\sum_j b_j\bmod 2\). Morphisms are even. Section~\ref{sec:complex}
treats arbitrary complex weights and both parity choices.

A weight is dominant if both lists are weakly decreasing.
For such a weight let \(V_0(\mu)\) be the simple \(\g_0\)-module of
highest weight \(\mu\), extended trivially across \(\g_1\). Write
\[
 K(\mu)=U(\g)\otimes_{U(\p)}V_0(\mu),\qquad
 L(\mu)=K(\mu)/\rad K(\mu).
\]
Write \(P(\mu)\) and \(I(\mu)\) for the projective cover and
injective envelope of \(L(\mu)\), respectively. We use ordinary
transpose as the anti-involution of the underlying associative
algebra \(U(\g)\). Thus
\[
 \tau(E_{ij})=E_{ji},\qquad \tau(xy)=\tau(y)\tau(x),\qquad
 (xf)(v)=f(\tau(x)v)
\]
on the contravariant dual \(D_\C V\). Transposition reverses the
order in the defining supercommutator relations, so these formulas
give an action without an extra parity sign. A tilting module has
both a Kac flag and a flag by the \(D_\C K(\mu)\). Denote the
indecomposable tilting module of highest weight \(\lambda\) by
\(T(\lambda)\).

Set \(A=\C[[t]]\), \(F=\C((t))\), and let \(\val\) be the
\(t\)-adic valuation, with \(\val(0)=\infty\). Write
\(\bar M=M/tM\), \(M_F=F\otimes_A M\) and
\(D_A M=\operatorname{Hom}_A(M,A)\), with the same dual action.
Let \(\delta\) be the trace on the first block of \(\g_0\).
On \(V_{0,A}(\mu)=V_0(\mu)\otimes_\C A\) add
\(t\delta(x)\id\) to the action of \(x\in\g_0\). Induction gives
\(K_A(\mu)\), with generic fiber \(K_F(\mu)\).
For \(z=\sum_{i=1}^m E_{ii}\) and \(h(\mu)=\mu(z)\), we have
\begin{equation}\label{eq:z}
 z|_{V_{0,A}(\mu)}=(h(\mu)+mt)\id,\qquad
 [z,x]=j x\quad(x\in\g_j).
\end{equation}

\smallskip
\noindent\textit{Choice of direction.}
The shift preserves all even coroot values and adds \(t\) to each
positive odd root factor, as in \cite[Section~2]{SZ1}. Indeed,
a linear shift preserving the even coroot values has constant
entries on each block. Its direction has the form
\[
 (a,\ldots,a\mid b,\ldots,b)=(a+b)\delta-b\operatorname{str}.
\]
The supertrace extends to a character of \(\g\) fixed by \(\tau\).
Twisting by its multiple transports the duality and leaves the
underlying bilinear forms unchanged. If \(a+b\ne0\), the remaining
change is the automorphism \(t\mapsto(a+b)t\) of \(A\), which
preserves the ideals \(t^dA\) and acts trivially on the residue
field. Consequently the filtrations of transported forms agree.
When \(a+b=0\) a character twist leaves an atypical Kac module
atypical. The generic splitting into typical simples used below
then fails for such a block.

Let \(M\) be finite free over \(A\) with an \(A\)-linear action of
\(\g\). A contravariant form \(B\) is an ordinary \(A\)-bilinear
form vanishing between opposite parities and satisfying
\(B(xv,w)=B(v,\tau(x)w)\). Symmetry, when asserted, means
\(B(v,w)=B(w,v)\) also on the odd subspace. In particular an odd
vector may have nonzero norm. The Gram map
\(b_B(v)=B(v,\cdot)\) is equivariant. Perfection means that
\(b_B\colon M\to D_A M\) is an isomorphism. Define
\begin{equation}\label{eq:defJ}
 N_d(B)=b_B^{-1}(t^dD_A M),\qquad
 J_B^d\bar M=\frac{N_d(B)+tM}{tM}\quad(d\ge0).
\end{equation}
These are submodules. We call the second filtration a Jantzen-type
filtration when the form is generically nondegenerate. The kernel of
reduction on \(N_d(B)\) is \(N_d(B)\cap tM\), which can strictly
contain \(tN_d(B)\). For example, if \(B\) is perfect then
\(N_1(B)=tM\) and \(J_B^1\bar M=0\).

Relative to a perfect form \(C\), put \(\Phi=b_C^{-1}b_B\). Then
\begin{equation}\label{eq:test}
 B(v,w)=C(\Phi v,w),\qquad N_d(B)=\{v\in M\mid\Phi v\in t^d M\}.
\end{equation}
More generally, if a map of free lattices has Smith bases
\((u_i),(v_i)\) with \(u_i\mapsto t^{a_i}v_i\), the inverse image
of \(t^d\) times the target is generated by
\(t^{\max(0,d-a_i)}u_i\). Its image in the reduced source is
\begin{equation}\label{eq:smith}
 \Span_\C\{\bar u_i\mid a_i\ge d\}.
\end{equation}
Zero columns have exponent \(\infty\) and are retained for every
\(d\). The exponents determine the dimensions. To identify the
subspaces we will also keep track of the source vectors.

\subsection{Projective lifts and their Kac flags}\label{sec:lifting}

Let \(\CA\) consist of the \(\g\)-modules finite over \(A\)
whose even restriction has the prescribed parity and admits an
isotypic decomposition
\[
 M|_{\g_0}=\bigoplus_\gamma V_{0,A}(\gamma)\otimes_A M_\gamma,
 \qquad M_\gamma=\operatorname{Hom}_{\g_0,A}(V_{0,A}(\gamma),M).
\]
Only finitely many \(M_\gamma\) are nonzero. We allow them to
have torsion so that the reductions \(M/t^dM\) are objects of
the same category.

\begin{lemma}\label{lem:isotypic}
The category \(\CA\) is abelian. Each functor \(M\mapsto M_\gamma\)
is exact and commutes with extension of scalars to \(\C\) and \(F\).
\end{lemma}
\begin{proof}
After subtracting \(t\delta\) from the even action, each summand
is \(V_0(\gamma)\otimes_\C M_\gamma\), with the Lie algebra acting
on the first factor. Any vector in the second factor lies in a
finite-dimensional complex subspace. Thus Schur's lemma applies
to maps from each finite-dimensional \(V_0(\gamma)\), regardless
of torsion. Every morphism is a sum of maps \(1\otimes f_\gamma\)
with \(f_\gamma\) linear over \(A\). Its kernel and cokernel
inherit the \(\g\)-action and have multiplicity modules
\(\ker f_\gamma\) and \(\operatorname{coker} f_\gamma\), finite
over \(A\) since \(A\) is Noetherian. The same decomposition
after scalar extension proves the last assertion.
\end{proof}

\begin{lemma}\label{lem:lift}
Each \(P(\gamma)\) has an \(A\)-free lift \(P_A(\gamma)\) in \(\CA\),
unique up to isomorphism. It is projective in \(\CA\). For
\(Q=P_A(\gamma)\), \(M\in\CA\) and \(S=\C,F\), the natural map
\begin{equation}\label{eq:base}
 \HomA(Q,M)\otimes_A S
 \longrightarrow\operatorname{Hom}_{\g,S}(Q\otimes_A S,M\otimes_A S)
\end{equation}
is an isomorphism.
\end{lemma}
\begin{proof}
Put \(Q_A(\gamma)=U(\g)\otimes_{U(\g_0)}V_{0,A}(\gamma)\).
By the Poincar\'e--Birkhoff--Witt theorem (PBW) and adjunction,
\[
 Q_A(\gamma)|_{\g_0}\simeq
 \Lambda(\g_{\bar1})\otimes_\C V_{0,A}(\gamma),\qquad
 \HomA(Q_A(\gamma),M)\simeq M_\gamma.
\]
For the first isomorphism use antisymmetrization of the odd
factors, which is \(\g_0\)-equivariant and induces the PBW
isomorphism on the associated graded. This puts \(Q_A(\gamma)\)
in \(\CA\). The second,
together with Lemma~\ref{lem:isotypic}, proves projectivity and
\eqref{eq:base} for \(Q_A(\gamma)\). Both properties pass to
direct summands since the image of a split idempotent commutes
with every base change.

The highest even type in \(L(\gamma)\) gives a surjection
\(\overline{Q_A(\gamma)}\to L(\gamma)\). Its source is projective
by the same adjunction. Lift this surjection to \(P(\gamma)\).
The lift still surjects since its image maps onto the simple
head, and the surjection splits. By \eqref{eq:base} the resulting
idempotent on \(\overline{Q_A(\gamma)}\) lifts to an element
\(a\in\EndA Q_A(\gamma)\) with \(a^2-a\in t\EndA Q_A(\gamma)\).
For \(f(X)=3X^2-2X^3\) we have
\[
 f(X)-X\in(X^2-X),\qquad f(X)^2-f(X)\in((X^2-X)^2).
\]
The iterates converge to an idempotent \(e\) in this finite,
hence complete, \(A\)-algebra. Its image \(P_A(\gamma)\)
is free over the local ring \(A\). For any other free lift \(N\),
projectivity lifts the identification of special fibers through
\(N\to\bar N\). The resulting map has unit determinant and is
an isomorphism.
\end{proof}

In particular, for a subobject \(N\subseteq M\) in \(\CA\),
applying \(\HomA(Q,-)\) to \(N\twoheadrightarrow (N+tM)/tM\)
shows that
\begin{equation}\label{eq:lift-image}
 \im\!\left(\HomA(Q,N)\to\Homg(\bar Q,\bar M)\right)
 =\Homg\bigl(\bar Q,(N+tM)/tM\bigr).
\end{equation}
This is the lifting statement needed for \(N=N_d(B)\).

\begin{lemma}\label{lem:flag}
The lift \(P_A(\gamma)\) has a flag by \(K_A(\mu)\) with the Kac
multiplicities of \(P(\gamma)\), in order of nonincreasing height
starting at the first nonzero submodule. Over \(F\) this flag
splits and every \(K_F(\mu)\) is absolutely simple and self-dual.
\end{lemma}
\begin{proof}
Induce in stages through \(\p\). The intermediate module is
\(W=\Lambda(\g_1)\otimes_\C V_{0,A}(\gamma)\), with \(\g_1\)
acting by exterior multiplication. Induction is exact by PBW.
Inducing the submodules of \(W\) of exterior degree at least \(j\)
gives \(Q^{\ge j}\subseteq Q_A(\gamma)\). Decompose
\(\Lambda^j(\g_1)\otimes_\C V_0(\gamma)\) into even simples with
multiplicities \(m_{\mu j}\). Then
\[
 Q^{\ge j}/Q^{\ge j+1}\simeq\bigoplus_\mu K_A(\mu)^{\oplus m_{\mu j}},
 \qquad m_{\mu j}>0\ \Longrightarrow\ h(\mu)=h(\gamma)+j.
\]
To see that the filtration is preserved by endomorphisms, order
PBW monomials with the lower odd factors on the left. A monomial
with \(k\) lower and \(d\) upper odd factors has \(z\)-eigenvalue
\(h(\gamma)+mt+d-k\) by \eqref{eq:z}. The generators of
\(Q^{\ge j}\) coming from \(W\) have \(d\ge j\), \(k=0\).
Every monomial in the quotient by \(Q^{\ge j}\) has \(d<j\).
The differences of these eigenvalues are units, so the composite
of any endomorphism with projection to the quotient vanishes on
the indicated generators.

For \(\mu,\nu\) of equal height a map
\(K_A(\mu)\to K_A(\nu)\) must send the generating even type into
the top \(z\)-eigenspace \(V_{0,A}(\nu)\). Thus the Hom space is
\(A\) for \(\mu=\nu\) and zero otherwise. The idempotent \(e\)
acts separately on the multiplicity spaces \(A^{m_{\mu j}}\).
Each image is free, so the filtration by \(eQ^{\ge j}\) refines
to a Kac flag. All successive quotients are free, making reduction
exact on the flag. The ordinary Kac characters are linearly
independent by triangularity in the highest weights. This proves
the assertion about multiplicities.

For \(\mu=(a_1,\ldots,a_m\mid b_1,\ldots,b_n)\), the odd factors
in Kac's typicality criterion \cite{Kac} are
\[
 a_i+b_j+m+1-i-j+t\ne0\qquad (i\in\{1,\ldots,m\}, j\in\{1,\ldots,n\}).
\]
Here is a direct verification of simplicity over every extension
of \(F\). Put \(e_{ij}=E_{i,m+j}\) and \(f_{ij}=E_{m+j,i}\). Since
\[
 [e_{ij},f_{ab}]=\delta_{jb}E_{ia}+\delta_{ia}E_{m+b,m+j},
\]
the action of \(e_{ij}\) on
\(\Lambda^k(\g_{-1})\otimes V_{0,A}(\mu)\) is affine in \(t\).
Moving the bracket to the inducing type contributes
\(t\delta_{ia}\delta_{jb}\), with the sign of the deleted
factor. The remaining commutators have no \(t\)-dependence.
Hence the coefficient of \(t\) is contraction by \(f_{ij}^*\).
For \(k>0\) these contractions have zero common kernel, since
\(\sum_{i,j} f_{ij}\wedge\iota_{f_{ij}^*}=k\id\) in degree \(k\).
Stacking the matrices of all the \(e_{ij}\) gives a matrix whose
coefficient of \(t\) has full column rank. A maximal column minor
of the stacked matrix therefore has nonzero leading coefficient. Every nonzero submodule splits into
\(z\)-eigenspaces, and a vector of least exterior degree in it must
have degree zero. This even type is absolutely simple and generates
the whole module. The normalized contravariant Kac form of
\cite[Section~2]{SZ1} is nonzero on its highest line, giving
self-duality over \(F\).

Finally, consider an extension
\[
 0\longrightarrow K_F(\mu)\longrightarrow E
 \longrightarrow K_F(\nu)\longrightarrow0
\]
with semisimple even restriction. If \(h(\nu)\ge h(\mu)\), a \(\g_0\)-linear
splitting lifts the generating \(\g_0\)-module of the quotient,
including its highest weight line. The image of the lift under
\(\g_1\) lies in the kernel and has \(z\)-eigenvalue
\(h(\nu)+mt+1\). No eigenvalue of the kernel has this form,
since they are \(h(\mu)+mt-k\) for \(k\ge0\). The lift is thus
\(\p\)-linear and induces a section. If \(h(\nu)<h(\mu)\),
duality reverses the extension and fixes both simple modules, so
the previous argument splits the dual sequence. Dualizing back
gives the splitting in this case too. Additivity for finite sums
now splits the flag.
\end{proof}

\subsection{Weight diagrams}

Write \([s]=\{1,\ldots,s\}\) and \(\Bset_s=2^{[s]}\), with
\([0]=\varnothing\). For a dominant integral \(\mu\) put
\[
 \begin{aligned}
 \xi_i&=a_i+1-i, & A_\mu&=\{\xi_i\mid i\in[m]\},\\
 \eta_j&=-b_j-m+j, & B_\mu&=\{\eta_j\mid j\in[n]\}.
 \end{aligned}
\]
Following \cite[(1.2)--(1.6)]{BS4}, mark the integer line by
\[
\begin{array}{c|cccc}
 & A_\mu\cap B_\mu & A_\mu\setminus B_\mu & B_\mu\setminus A_\mu
 & \mathbb Z\setminus(A_\mu\cup B_\mu)\\ \hline
 \text{symbol}&\vee&\times&\circ&\wedge
\end{array}
\]
The two ordered lists, the first decreasing and the second increasing,
recover \(\mu\). Its atypicality is \(r=|A_\mu\cap B_\mu|\).
The positions marked \(\times,\circ\) are fixed in each block.
Ignore them when pairing vertices. Repeatedly join a neighboring
\(\vee\wedge\) by a cup below the line and remove the two vertices
from further pairing. This pairs every \(\vee\). Give each remaining
active vertex a ray. Denote the result by \(\underline\mu\) and
its reflection by \(\overline\mu\).

Number the cups by increasing left endpoint. For \(S\subseteq[r]\)
let \(\mu^S\) be the weight obtained by interchanging the symbols
at the endpoints of the cups in \(S\), keeping the original cups
fixed. The disjointness of the endpoints implies that the \(2^r\)
weights \(\mu^S\) are distinct. Throughout, \(i\) indexes a cup
of a single diagram. We use a separate index \(j\) for the closed
circles obtained by superposing two diagrams in Section~\ref{sec:order}.

Fix \(\lambda\) of atypicality \(r\). Pair neighboring
\(\wedge\vee\)'s in its diagram by the reverse procedure and
interchange all paired symbols to obtain \(\alpha\). Removing the
innermost pairs successively shows that \(\lambda=\alpha^{[r]}\).
Put \(P=P(\alpha)\) and \(P_A=P_A(\alpha)\). If the endpoints of
cup \(i\) of \(\alpha\) are \(\ell_i<d_i\), then
\begin{equation}\label{eq:height}
 h(\mu)=\sum_{v\in A_\mu}v+\binom m2,\qquad
 h(\alpha^S)-h(\alpha)=\sum_{i\in S}(d_i-\ell_i).
\end{equation}
Here the endpoints are the original integers, including gaps at
fixed symbols. In particular \(\lambda\) has strictly greatest height
among the weights \(\alpha^S\).

\begin{figure}[htbp]
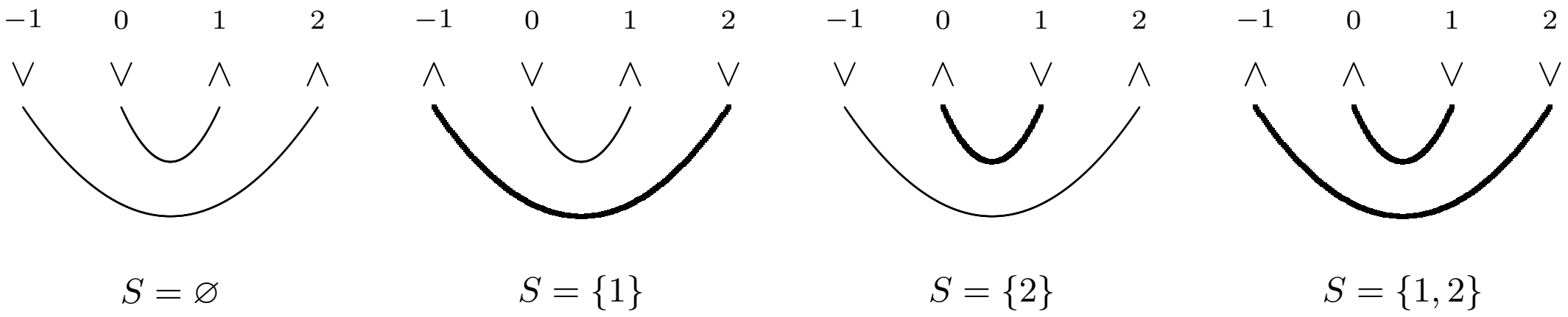

\centering
\cupdiagram{\vee}{\vee}{\wedge}{\wedge}{0.45pt}{0.45pt}{S=\varnothing}%
\hfill
\cupdiagram{\wedge}{\vee}{\wedge}{\vee}{1.15pt}{0.45pt}{S=\{1\}}%
\hfill
\cupdiagram{\vee}{\wedge}{\vee}{\wedge}{0.45pt}{1.15pt}{S=\{2\}}%
\hfill
\cupdiagram{\wedge}{\wedge}{\vee}{\vee}{1.15pt}{1.15pt}{S=\{1,2\}}%
\caption{The four orientations of the fixed nested cups of \(\alpha\).
Thick arcs mark the reversals in \(S\). The corresponding heights
are \(0,3,1,4\), respectively.}\label{fig:cups}
\end{figure}

For instance, take \(\gl(2\mid2)\) and let \(\alpha\) have its two
\(\vee\)'s at \(-1,0\). The outer cup \((-1,2)\) has index \(1\)
and the inner cup \((0,1)\) has index \(2\). Reversing either
cup adds one to the diagram degree, whereas their contributions
to the height are \(3\) and \(1\), respectively.
Figure~\ref{fig:cups} displays the four possibilities.

\subsection{The graded Kac flag and the radical layers}

We recall the consequences of the diagram algebra description that
will be used throughout. The equivalence in \cite[Theorem~1.1]{BS4}
sends \(L(\gamma),K(\gamma),P(\gamma)\) to the simple, cell and
indecomposable projective with label \(\gamma\), respectively.
In particular their \(V(\gamma)\) is our \(K(\gamma)\). The
grading refers to the corresponding diagram modules, with the
heads of projectives and Kac modules in degree zero and
\((V\langle j\rangle)_i=V_{i-j}\). We write \(\mchar\) for the
ordinary character and use \(\rad^0 V=V\), \(\soc^0 V=0\).

\begin{theorem}\label{thm:layers}
We have \(T(\lambda)\simeq P\simeq I(\alpha)\).
\begin{enumerate}[(i)]
\item The graded Kac flag of \(P\) has sections
\(K(\alpha^S)\langle |S|\rangle\), \(S\in\Bset_r\), each once.
In particular \((P_A)_F=\bigoplus_{S\in\Bset_r}V_S\) with
\(V_S\simeq K_F(\alpha^S)\).
\item The Loewy length of \(P\) is \(2r+1\). For \(0\le d\le2r+1\),
\[
 \rad^dP=\soc^{2r+1-d}P,\qquad
 \Endg P\simeq\C[x_1,\ldots,x_r]/(x_1^2,\ldots,x_r^2).
\]
\item For \(0\le d\le 2r\), with \(\beta\) ranging over the block,
\begin{equation}\label{eq:layers}
 \rad^dP/\rad^{d+1}P\simeq
 \bigoplus_{\beta}\ \bigoplus_{\substack{S,U\in\Bset_r\\
       \alpha^S=\beta^U,\ |S|+|U|=d}}L(\beta).
\end{equation}
\end{enumerate}
\end{theorem}
\begin{proof}
Let \(\Kalg=\bigoplus_{j\ge0}\Kalg_j\) be the locally unital
diagram algebra of the block, with \(\Kalg_0=\bigoplus_\gamma\C e_\gamma\).
We identify \(P\) with the left module \(\Kalg e_\alpha\).
Its diagram basis consists of the oriented diagrams
\(\underline\beta\,\mu\,\overline\alpha\) with varying \(\beta,\mu\).
The labels \(\mu\) compatible with the fixed caps \(\overline\alpha\)
have one \(\vee\) on each cap and only \(\wedge\)'s on its rays.
They are exactly the \(\alpha^S\). A cap is clockwise precisely
when its left endpoint has label \(\wedge\). Thus the degree of
\(\alpha^S\overline\alpha\) is \(|S|\).

In the Bruhat order of \cite[Section~1]{BS4}, a move upward
interchanges a \(\vee\) with a \(\wedge\) to its right, increasing
\(h\) strictly. We may therefore list the middle labels in order
of nonincreasing height, breaking ties arbitrarily. The subspaces
spanned by diagrams with middle label in successive initial
segments form the graded cell flag of \cite[Theorem~5.1]{BS1}.
The quotient for \(\alpha^S\) is the cell module shifted by its
cap degree \(|S|\). Its first submodule, for \(S=[r]\), is
\(K(\lambda)\langle r\rangle\). Lemma~\ref{lem:flag} gives the
generic decomposition. Each simple occurs once, so the subspaces
\(V_S\) are uniquely determined.

Every weight in this block has maximal defect \(r\), since every
\(\vee\) is paired. For the graded duality \(\circledast\)
defined by reflecting diagrams, \cite[Theorem~6.1]{BS2} gives
\(P^{\circledast}\simeq P\langle-2r\rangle\). The reflection
duality fixes the simples in degree zero, so the ungraded dual of
\(P\) for this duality is \(I(\alpha)\). The transpose duality
also fixes each simple by its highest weight. Thus
\(D_\C P\simeq I(\alpha)\simeq P\), without needing to identify
the two duality functors. Dualizing the Kac flag gives a dual Kac
flag. As \(\lambda\) is the greatest label and occurs just once,
\(P\) is \(T(\lambda)\), in agreement with \cite[Theorem~4.37(ii)]{Br}.

Let \(\mathfrak a=\bigoplus_{j>0}\Kalg_j\). This ideal kills
every simple module, and \(V/\mathfrak aV\) is semisimple. Thus
\(\rad V=\mathfrak aV\) for finite-length \(V\). Quadraticity
\cite[Lemma~5.10]{BS2} implies generation in degrees zero and one,
whence
\begin{equation}\label{eq:rad}
 \rad^dP=\mathfrak a^dP=P_{\ge d}:=\bigoplus_{j\ge d}\Kalg_j e_\alpha.
\end{equation}
The lowest degree is zero, so graded duality gives top degree
\(2r\). It also gives
\[
 \soc^i(P^{\circledast})=(P/\rad^i P)^{\circledast}
 =(P^{\circledast})_{\ge1-i}.
\]
Shifting back proves rigidity and the Loewy length assertion.

Evaluation at \(e_\beta\) identifies
\[
 H_\beta:=\Homg(P(\beta),P)\simeq e_\beta\Kalg e_\alpha,\qquad
 (\Endg P)^{\mathrm{op}}\simeq e_\alpha\Kalg e_\alpha .
\]
Postcomposition acts by right multiplication. The corner has \(r\)
two-arc circles. The generator \(x_i\) is the basis diagram with
only the \(i\)-th circle clockwise, of degree two. In each factor
the anticlockwise circle acts as the unit and the product of
two clockwise circles vanishes by the surgery rules of
\cite[Sections~3 and 6]{BS1}. Different circles act independently.
Their squarefree products give the full orientation basis, as in
\cite[p.~377]{BS4}. This proves (ii).

For arbitrary \(\beta\), each basis diagram of \(e_\beta\Kalg e_\alpha\)
has a unique middle label \(\alpha^S=\beta^U\) and degree
\(|S|+|U|\), counting clockwise caps and cups.
The vertex functor \(V\mapsto e_\beta V\) is exact and has dimension
one on \(L(\beta)\) and zero on all other simples.
Taking degree \(d\) in \eqref{eq:rad} proves (iii).
\end{proof}

\begin{lemma}\label{lem:flag-comparison}
Fix a nonincreasing height order on the labels \(\alpha^S\),
including an order on ties. The integral flag of
Lemma~\ref{lem:flag} with this order reduces to the graded cell
flag of Theorem~\ref{thm:layers}\textup{(i)} with its grading
forgotten.
\end{lemma}
\begin{proof}
In fact a Kac flag of \(P\) in this order is unique as a chain of
submodules. Suppose that the previous term \(M'\) is known and
let \(\mu\) be the next label. Among the remaining sections,
\(h(\mu)\) is maximal. In each \(K(\nu)\) the \(z\)-eigenvalues
are \(h(\nu)-k\), with \(k\ge0\), and the top eigenspace is
\(V_0(\nu)\). Therefore the \(z\)-eigenspace of \(P/M'\) at
\(h(\mu)\) is the direct sum of the generating even types of
the remaining sections of that height. These are pairwise
nonisomorphic and each occurs once. The next term modulo \(M'\)
is generated by the unique copy of \(V_0(\mu)\) in this eigenspace,
so it is determined by \(M'\) and \(\mu\). Induction proves
uniqueness. Both the reduced integral flag and the cell flag have
this order, which proves the claim.
\end{proof}

\begin{lemma}\label{lem:perfect}
The lift \(P_A\) admits a perfect symmetric contravariant form
\(B_*\). Its generic summands \(V_S\) are mutually orthogonal.
Every equivariant endomorphism of \(P_A\) acts on each \(V_S\)
by a scalar in \(A\) and is self-adjoint for \(B_*\).
\end{lemma}
\begin{proof}
Each even type is self-dual under transpose, so \(D_A P_A\)
belongs to \(\CA\) and reduces to \(D_\C P\). Lift an isomorphism
\(P\to D_\C P\) by \eqref{eq:base}. Its determinant is a unit,
giving a perfect form \(B_*\). The \(V_S\) are pairwise
nonisomorphic, absolutely simple and self-dual, so the form
makes them mutually orthogonal and is nondegenerate on each.
On each summand the transpose form is a scalar multiple of the
original form. Distinct weights are orthogonal since \(\tau\)
fixes the Cartan subalgebra pointwise. The highest weight line
therefore has nonzero norm. Evaluating on this line gives scalar
one, proving symmetry over \(F\) and hence over \(A\).
Every endomorphism is scalar on each summand and hence self-adjoint.
The scalars satisfy its monic characteristic polynomial over \(A\),
which is integrally closed in \(F\).
\end{proof}

\section{Integral endomorphisms and projective Hom spaces}\label{sec:order}

\subsection{Spectral coordinates}

Fix a perfect form \(B_*\) as in Lemma~\ref{lem:perfect}. Put
\(R=\EndA P_A\) and let \(\pi_S\) denote the generic projection
onto \(V_S\). By \eqref{eq:base} and Theorem~\ref{thm:layers},
\[
 R_F=F^{\Bset_r},\qquad
 \bar R=\C[x_1,\ldots,x_r]/(x_i^2\mid i\in[r]).
\]
The action on the \(V_S\) embeds \(R\) into \(A^{\Bset_r}\).
Thus \(R\) is commutative and free of rank \(2^r\) as an
\(A\)-module. Denote the coordinate maps by \(\chi_S\). The algebra \(R\) is local since
it is finite over \(A\) and \(\bar R\) is local. Write
\(\mathfrak n=(x_1,\ldots,x_r)=\rad\bar R\).

The two fibers leave the embedding undetermined. For example, all
the orders
\[
 E_j=\{(x,y)\in A^2\mid x-y\in t^jA\},\qquad j\ge1,
\]
have generic fiber \(F^2\) and special fiber \(\C[X]/(X^2)\), since
\((0,t^j)^2=t^j(0,t^j)\). The least \(d\) with \(t^d(0,1)\in E_j\)
is nevertheless \(j\). To find the order in our case we construct
central elements whose eigenvalues already separate the required
coordinates to first order.

For \(p=(p_S)\in F^{\Bset_r}\) set
\begin{equation}\label{eq:form}
 \Psi_p=\sum_S p_S\pi_S,\qquad B_p(v,w)=B_*(\Psi_pv,w).
\end{equation}
Perfection identifies the integral contravariant forms with those
\(p\) for which \(\Psi_p\in R\).

\begin{lemma}\label{lem:center}
For every \(i\in[r]\) the generic endomorphism
\[
 Z_i=t\sum_{S\ni i}\pi_S
\]
is the action of an even central element of \(U(\g)\otimes_\C A\).
In particular \(Z_i\in R\) and \(Z_i^2=tZ_i\).
\end{lemma}
\begin{proof}
We first specify the normalization of the central character.
In the upper triangular convention of Molev and Retakh
\cite[(2.1), (2.4)--(2.6), Theorem~4.1 and Example~4.2]{MR},
the shifted variables at \(\mu+t\delta\) are
\[
 X_i=a_i+t-i+1=\xi_i+t,\qquad
 Y_j=b_j+m-j=-\eta_j.
\]
The Harish--Chandra image of their \(k\)-th power sum is
\(\sum_i X_i^k+(-1)^{k-1}\sum_j Y_j^k\) for \(k\ge1\).
Thus the odd contribution is \(-\sum_j\eta_j^k\) for every \(k\).
These polynomial identities extend to \(A\). Taking the constant
polynomial \(1\) to the scalar \(m-n\) and extending by
\(A\)-linearity gives, for each \(f\in A[s]\), an even central
element \(c_f\) with
\begin{equation}\label{eq:HC}
 \chi_{\mu+t\delta}(c_f)
 =\sum_{a\in A_\mu} f(a+t)-\sum_{b\in B_\mu}f(b).
\end{equation}

For \(\mu=\alpha^S\) the paired positions are
\(q_j(S)=d_j\) for \(j\in S\) and \(q_j(S)=\ell_j\) otherwise.
The unpaired positions contribute a scalar \(b(f)\) independent
of \(S\). Hence the character of \(c_f-b(f)1\) is
\[
 \sum_{j=1}^r\big(f(q_j(S)+t)-f(q_j(S))\big).
\]
For \(f=s\) this gives \(rt\), and for \(f=s^2\) it gives
\(2t\sum_j q_j(S)+rt^2\). In particular, the quadratic character
detects the displacement of a paired position with coefficient
\(2t\).

Let \(E_0\) be the set of the \(2r\) endpoints. Choose
\[
 g_i(s)=\prod_{a\in E_0\setminus\{d_i\}}\frac{s-a}{d_i-a},
 \qquad f_i(s+t)-f_i(s)=t g_i(s).
\]
The denominators are nonzero complex numbers. The second equation
has a solution in \(A[s]\) because the divided difference of
\(s^{k+1}\) is \((k+1)s^k\) plus terms of lower degree. Subtraction
of the leading terms proves surjectivity by induction. For one
cup \((\ell,d)\) we can take
\(f(s)=(s-\ell)(s-\ell-t)/(2(d-\ell))\).
In general \(c_{f_i}-b(f_i)1\) acts on \(V_S\) by
\(t\sum_j g_i(q_j(S))=t\ind_{\{i\in S\}}\).
\end{proof}

\subsection{The integral endomorphism algebra}

\begin{theorem}\label{thm:order}
There is an isomorphism
\begin{equation}\label{eq:order}
 A[z_1,\ldots,z_r]/(z_i^2-tz_i\mid i\in[r])
 \longrightarrow R,\qquad z_i\longmapsto Z_i .
\end{equation}
The form \(B_p\) is integral if and only if
\begin{equation}\label{eq:admiss}
 \Delta_Ep:=\sum_{S\subseteq E}(-1)^{|E|-|S|}p_S
 \in t^{|E|}A\qquad(E\subseteq[r]).
\end{equation}
For each \(S\), the least \(d\ge0\) with \(t^d\pi_S\in R\) is \(r\).
\end{theorem}
\begin{proof}
Lemma~\ref{lem:center} defines the indicated map. All \(\chi_S\)
induce the same map \(\bar R\to\C\), since that map must kill
\(\mathfrak n\) and fix scalars. Define
\[
 \partial_i:\bar R\longrightarrow\C,\qquad
 \partial_i(\bar X)=
 \frac{\chi_{\{i\}}(X)-\chi_\varnothing(X)}{t}\pmod t .
\]
The numerator lies in \(tA\). Changing \(X\) to \(X+tY\) changes the
quotient by \(\chi_{\{i\}}(Y)-\chi_\varnothing(Y)\in tA\), so the
last reduction makes \(\partial_i\) independent of the lift.
If \(\bar X,\bar Y\in\mathfrak n\), all their lifted eigenvalues
belong to \(tA\). It follows that \(\partial_i(\bar X\bar Y)=0\).
As \(\partial_i(\bar Z_j)=\delta_{ij}\), the classes of the
\(\bar Z_j\) form a basis of the \(r\)-dimensional space
\(\mathfrak n/\mathfrak n^2\). This argument requires no choice of
an identification of the individual \(\bar Z_j\) with the
diagram generators \(x_i\).

Write \(Z_E=\prod_{i\in E}Z_i\), including \(Z_\varnothing=1\).
Products of \(k\) generators span \(\mathfrak n^k/\mathfrak n^{k+1}\)
and \(\bar Z_i^2=0\). Since \(\mathfrak n^{r+1}=0\), the \(\bar Z_E\)
span \(\bar R\). Nakayama's lemma gives spanning over \(A\).
The evaluation matrix has entries
\(\chi_S(Z_E)=t^{|E|}\ind_{\{E\subseteq S\}}\).
Ordering the subsets by increasing cardinality makes it triangular
with nonzero diagonal. This proves \eqref{eq:order}. Subset
inversion gives
\begin{equation}\label{eq:inverse}
 \Psi_p=\sum_E c_E Z_E,\qquad p_S=\sum_{E\subseteq S}t^{|E|}c_E,
 \qquad c_E=t^{-|E|}\Delta_Ep .
\end{equation}
Indeed, the contribution of \(c_D\) to \(\Delta_Ep\), for
\(D\subseteq E\), is \(t^{|D|}c_D(1-1)^{|E|-|D|}\).
This proves \eqref{eq:admiss}. Finally,
\begin{equation}\label{eq:projector}
 t^r\pi_S=\prod_{i\in S}Z_i\prod_{i\notin S}(t\id-Z_i),
 \qquad \overline{t^r\pi_S}=(-1)^{r-|S|}\bar Z_{[r]}\ne0 .
\end{equation}
Any smaller denominator would make this reduction zero.
\end{proof}

\begin{cor}\label{cor:smith-order}
Let \(\widetilde R=A^{\Bset_r}\). The conductor of \(R\) in
\(\widetilde R\) is \(t^r\widetilde R\), and
\begin{equation}\label{eq:smith-order}
 \widetilde R/R\simeq
 \bigoplus_{k=1}^r (A/t^kA)^{\oplus\binom rk}.
\end{equation}
For \(r\ge1\) this quotient has length \(r2^{r-1}\).
\end{cor}
\begin{proof}
An ideal of \(\widetilde R\) is the sum of its coordinate ideals,
so \eqref{eq:projector} gives the largest ideal contained in \(R\).
The matrix of the inclusion is
\[
 (\ind_{\{E\subseteq S\}})_{S,E}\,\diag(t^{|E|})_E .
\]
The first factor is unitriangular over \(A\), leaving the second
as a Smith form. Each index belongs to \(2^{r-1}\) subsets, so
\(\sum_E |E|=r2^{r-1}\) if \(r\ge1\).
\end{proof}

The rank-two relation in \eqref{eq:order} occurs in deformations
of the Frobenius algebra of a circle \cite{Kh}. The same presentation
and evaluation functions arise by base change from the equivariant
cohomology of a product of projective lines \cite{TW,Cho}.
For example, on each projective line take the circle action
with weights \(0,1\). The equivariant projective bundle formula
gives \(z(z-t)=0\) for the first Chern class of the tautological
line with fixed-point values \(0,t\). Taking the product with the
diagonal circle action and completing at \(t=0\) gives
\eqref{eq:order}. In our setting the generic simples fix the
coordinates, and the conductor determines the denominators of
their projections.

\subsection{The special fiber at a vertex}

Fix \(\beta\) in the block. Let
\(\Omega_\beta=\{S\subseteq[r]\mid\alpha^S=\beta^U
\text{ for some }U\subseteq[r]\}\).
Place \(\underline\beta\) below the integer line and
\(\overline\alpha\) above it. The middle label must assign opposite
symbols to the endpoints of each arc and \(\wedge\) to every ray.
The labels along a line are forced, starting from either ray.
If these requirements conflict, \(H_\beta=0\). Otherwise each
closed circle admits two orientations independently, since the
arcs alternate between cups and caps.

Suppose \(H_\beta\ne0\) and number the circles from \(1\) to
\(c=c_\beta\). Name their two orientations \(0,1\) in any order.
Write \(D_j^a\) for the set of caps of \(\alpha\) reversed on
circle \(j\) in orientation \(a\) and \(D_{\mathrm{line}}\) for those
reversed on lines. Then \(D_j^0,D_j^1\) partition the set \(D_j\)
of caps on circle \(j\). The bijection
\(\iota_\beta:\Bset_c\to\Omega_\beta\) is given by
\begin{equation}\label{eq:iota}
 \iota_\beta(T)=D_{\mathrm{line}}\cup
 \bigcup_{j\in T}D_j^1\cup\bigcup_{j\notin T}D_j^0 .
\end{equation}
The sets \(T\) record generic labels. For the diagram basis
\(h_T\) of \(H_\beta\) we use the geometric convention that \(T\)
lists the clockwise circles, regardless of the preceding names.

\begin{lemma}\label{lem:circle}
In the diagram basis we have
\begin{equation}\label{eq:degree}
 \deg h_T=r-c+2|T|,\qquad
 \mathfrak n^k H_\beta=\Span_\C\{h_T\mid |T|\ge k\}.
\end{equation}
In particular \(H_\beta\) is cyclic over \(\bar R\), generated by
\(h_\varnothing\).
\end{lemma}
\begin{proof}
Place the corner diagram for \(x_i\) above the diagram for \(h_T\)
and join corresponding rays as in \cite[Theorem~6.1]{BS1}. Each
cup of the upper diagram belongs to its own two-arc circle. The
other arc of that circle is an exterior cap. Thus no earlier
surgery can touch this circle before its cup is cut. When the
cup is cut, the matching cap below lies on a different component.
The operation merges these two components, even for nested cups.
There is no split and hence no sum of orientations.

Figure~\ref{fig:merge} shows the two local configurations.
\begin{figure}[htbp]
\centering
\begingroup\setlength{\unitlength}{0.91mm}
\begin{picture}(96,29)
\put(0,0){\begin{picture}(42,29)
 \qbezier(2,21)(10,32)(18,21)\qbezier(2,21)(10,10)(18,21)
 \qbezier(2,7)(10,18)(18,7)\qbezier(2,7)(10,-4)(18,7)
 \put(10,21){\makebox(0,0){\small\(a\)}}
 \put(10,7){\makebox(0,0){\small\(u\)}}
 \qbezier[5](10,12.5)(10,14)(10,15.5)
 \put(24,14){\makebox(0,0){\(\longrightarrow\)}}
 \qbezier(30,21)(38,32)(46,21)\qbezier(30,7)(38,-4)(46,7)
 \put(30,7){\line(0,1){14}}\put(46,7){\line(0,1){14}}
 \put(38,14){\makebox(0,0){\small\(au\)}}
\end{picture}}
\put(50,0){\begin{picture}(46,29)
 \qbezier(2,21)(10,32)(18,21)\qbezier(2,21)(10,10)(18,21)
 \qbezier(2,7)(10,18)(18,7)
 \put(2,2){\line(0,1){5}}\put(18,2){\line(0,1){5}}
 \put(10,21){\makebox(0,0){\small\(a\)}}
 \put(10,7){\makebox(0,0){\small\(y\)}}
 \qbezier[5](10,12.5)(10,14)(10,15.5)
 \put(24,14){\makebox(0,0){\(\longrightarrow\)}}
 \qbezier(30,21)(38,32)(46,21)
 \put(30,2){\line(0,1){19}}\put(46,2){\line(0,1){19}}
 \put(38,14){\makebox(0,0){\small\(ay\)}}
\end{picture}}
\end{picture}\endgroup
\caption{Surgery with a two-arc circle labelled \(a\). Its partner is
a circle labelled \(u\) on the left and a line labelled \(y\) on the
right. The dotted segments indicate the two arcs to be cut.}
\label{fig:merge}
\end{figure}
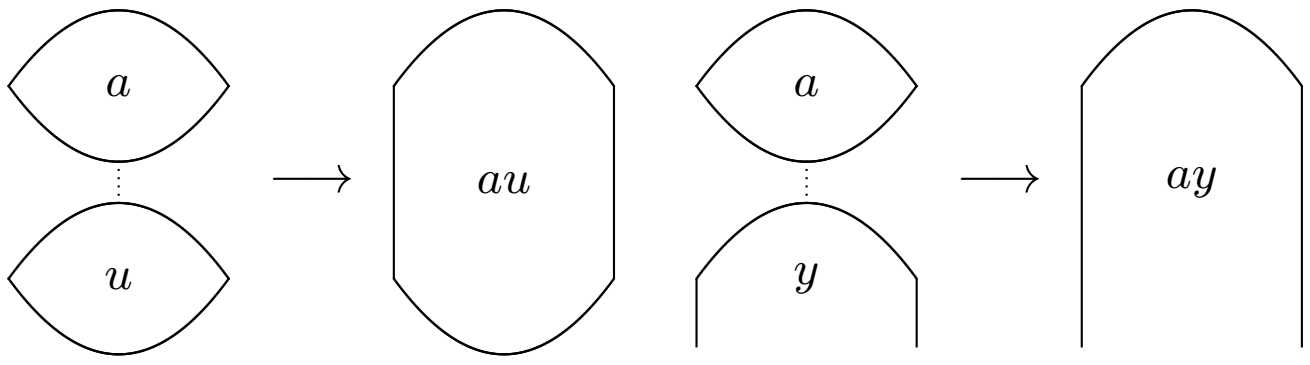
Here \(1,x\) label anticlockwise and clockwise circles, respectively,
and \(y\) labels a line. The merge rules
\cite[(3.4), (6.1)]{BS1} are
\[
\begin{array}{c|ccc}
 &1&x&y\\ \hline
 1&1&x&y\\
 x&x&0&0
\end{array}
\]
All upper circles except the \(i\)-th carry \(1\), so each contributes
a single term with coefficient one. The \(i\)-th carries \(x\).
Consequently
\[
 h_Tx_i=\begin{cases}
 h_{T\cup\{j\}},& i\in D_j,\ j\notin T,\\
 0,&\text{otherwise}.
 \end{cases}
\]
Every circle contains a cap. Choosing one cap on each circle of
\(T\) produces \(h_T\) from \(h_\varnothing\). A product of \(k\)
generators that acts nontrivially adds exactly \(k\) clockwise
circles, proving the second identity of \eqref{eq:degree}.
As \(\deg x_i=2\), the minimum and maximum degrees are \(d_0\)
and \(d_0+2c\), where \(d_0=\deg h_\varnothing\). Graded duality
fixes the vertex \(\beta\) and interchanges degrees \(d\) and
\(2r-d\) by Theorem~\ref{thm:layers} and its proof. Thus \(d_0=r-c\).
\end{proof}

Two consequences will be used below. The polynomial recording
the multiplicity of \(L(\beta)\) in the radical layers is
\begin{equation}\label{eq:poly}
 \sum_{d\ge0}[\rad^dP/\rad^{d+1}P:L(\beta)]q^d
 =q^{r-c}(1+q^2)^c .
\end{equation}
More precisely, by \eqref{eq:rad} the subspace at step \(d\) is
\begin{equation}\label{eq:target}
 e_\beta\rad^dP=\mathfrak n^{k_d}H_\beta,\qquad
 k_d=\max\{0,\lceil(d-r+c)/2\rceil\}.
\end{equation}
For submodules of \(P\), equality at every vertex is equality of
submodules, since a module over \(\Kalg\) is the direct sum of
its vertex spaces.

\subsection{The integral lattice at a vertex}

Let \(\HA=\HomA(P_A(\beta),P_A)\), a finite free \(A\)-module
reducing to \(H_\beta\) by \eqref{eq:base}. For \(\Phi=\Psi_p\in R\)
the subspace corresponding to \(J^d_{B_p}P\) is given by
\begin{equation}\label{eq:hom}
 e_\beta J^d_{B_p}P=
 \im\big(\{f\in\HA\mid\Phi f\in t^d\HA\}\longrightarrow H_\beta\big).
\end{equation}
Indeed, \(f\) maps into \(N_d(B_p)\) precisely when \(\Phi f\) is
divisible by \(t^d\) in \(\HA\), since its quotient by \(t^d\)
is equivariant by torsion-freeness of \(P_A\). Conversely, compose
a map \(P(\beta)\to J^d_{B_p}P\) with reduction on \(P_A(\beta)\).
The epimorphism \(N_d(B_p)\to J^d_{B_p}P\) belongs to \(\CA\).
Projectivity in Lemma~\ref{lem:lift} lifts the composite to a map
into \(N_d(B_p)\). Composing with its inclusion in \(P_A\) gives
the required \(f\).

Assume \(H_\beta\ne0\). Over \(F\) there is one Hom line for
each common label by Theorem~\ref{thm:layers}. Index these lines
by \(T\in\Bset_c\) via \eqref{eq:iota}. On this set define
\(w_j(T)=t\ind_{\{j\in T\}}\) and \(w_I=\prod_{j\in I}w_j\).

\begin{theorem}\label{thm:lattice}
Let \(h\in\HA\) lift the diagram vector \(h_\varnothing\). Each common projection
\(\pi_Sh\) is nonzero. In these generic coordinates,
\begin{equation}\label{eq:lattice}
 \HA=\bigg(\bigotimes_{j=1}^c A[w_j]/(w_j^2-tw_j)\bigg)h
     =\bigoplus_{I\subseteq[c]}A w_Ih ,
\end{equation}
where tensor products are over \(A\). Moreover
\begin{equation}\label{eq:spans}
 \Span_\C\{\overline{w_Ih}\mid |I|\ge k\}
  =\mathfrak n^k H_\beta
  =\Span_\C\{h_T\mid |T|\ge k\}.
\end{equation}
\end{theorem}
\begin{proof}
By Lemma~\ref{lem:circle}, \(\HA=Rh+t\HA\), so Nakayama's
lemma gives \(\HA=Rh\). Inverting \(t\) shows that \(h\) must
project nontrivially to each common Hom line. Taking \(\pi_Sh\)
as basis of that line identifies \(\HA\) with the restriction of
\(R\) to \(\Omega_\beta\). In these coordinates
\[
 Z_i|_{\Omega_\beta}=
 \begin{cases}
 t\ind_{\{i\in D_{\mathrm{line}}\}},&\text{if cap }i\text{ lies on a line},\\
 w_j,&i\in D_j^1,\\
 t-w_j,&i\in D_j^0 .
 \end{cases}
\]
Each \(w_j\) is therefore obtained from a cap of its circle.
Theorem~\ref{thm:order} gives generation. The quadratic
relations reduce products to squarefree monomials, whose evaluation
matrix \((t^{|I|}\ind_{\{I\subseteq T\}})_{T,I}\) is triangular
with nonzero diagonal. This proves \eqref{eq:lattice}.

The image of \(\mathfrak n\), generated by the \(\bar Z_i\), is
\((\bar w_1,\ldots,\bar w_c)\). Its \(k\)-th power is spanned by
the squarefree monomials of degree at least \(k\). Applying
Lemma~\ref{lem:circle} proves \eqref{eq:spans}. In particular, the
two bases define the same subspaces at every step, even without
matching their individual vectors.
\end{proof}

\medskip
\noindent\textit{Example (one circle).}
In the coordinates given by \(h\), the lattice is
\(L=A(1,1)+A(0,t)\subset A^2\). The vector \((0,t)\) has nonzero
image in \(L/tL\) since \((0,1)\notin L\). Reduction in the
ambient \(A^2\) would lose precisely the higher-degree direction.

\subsection{Composition in opposite directions}\label{sec:composition}

We will need a comparison between the two lattices obtained by
interchanging the projectives. Denote the algebra in parentheses
in \eqref{eq:lattice} by \(R_c\), with \(R_0=A\). Interchanging
the two diagrams reflects the circles. It only permutes the
coordinates \(w_j\) and may replace some by \(t-w_j\). Thus the
restrictions of both endomorphism rings to the common labels give
the same subalgebra \(R_c\subseteq A^{\Bset_c}\). Both Hom
lattices are free of rank one over this algebra, with the actions
given by composition on either side.

\begin{lemma}\label{lem:composition}
Let \(h:P_A(\beta)\to P_A\) and \(h':P_A\to P_A(\beta)\)
be generators of the respective Hom lattices over \(R_c\).
On each common generic simple the two composites \(hh'\) and
\(h'h\) have the same scalar, of order \(r-c\). On all other
generic simples the respective composites vanish.
\end{lemma}
\begin{proof}
Let \(\rho_r:R\to A\) extract the coefficient of \(Z_{[r]}\) in
\eqref{eq:inverse}. For the analogous map \(\rho_c:R_c\to A\)
use \(w_{[c]}\). For each rank the pairing obtained by applying
this functional to products is perfect. In one factor its matrix
in the basis \(1,w\) is \(\left(\begin{smallmatrix}0&1\\1&t\end{smallmatrix}\right)\),
and the full pairing is a tensor product.

The composition pairing
\[
 \HA\times\HomA(P_A,P_A(\beta))\longrightarrow A,\qquad
 (f,g)\longmapsto\rho_r(fg)
\]
is also perfect. By \eqref{eq:base} it suffices to prove this
modulo \(t\), where the spaces have the same dimension. For
\(0\ne\bar f:P(\beta)\to P\), its image contains the simple socle
of \(P\). Projectivity of \(P\) lifts the composite
\(P\twoheadrightarrow L(\alpha)\hookrightarrow\im\bar f\)
through \(\bar f\), giving \(\bar g\). The map \(\bar f\bar g\)
is nonzero and annihilated by \(\mathfrak n\), since every
nilpotent endomorphism kills the simple socle. Hence it spans
\(\soc\bar R=\C\bar Z_{[r]}\), and its top coefficient is nonzero.

In the chosen generators the composition pairing is
\((x,y)\mapsto L(xy)\), where \(L(x)=\rho_r((xh)h')\) on
\(R_c\). Perfection of the two pairings gives
\(L(x)=\rho_c(bx)\) with \(b\in R_c^\times\). Indeed the pairing given
by \(\rho_c\) identifies \(R_c\) with its dual, and the
second then corresponds to invertible multiplication by \(b\).
Let \(a_T\) be the common scalar of the two composites at the
label indexed by \(T\), and set \(S=\iota_\beta(T)\).
These scalars agree since the intertwiners on a common simple are
scalar multiples of inverse isomorphisms. Comparing coefficients
of the value \(x(T)\) over \(F\) in the two expressions for
\(L(x)\) gives, by \eqref{eq:inverse},
\[
 t^{-r}(-1)^{r-|S|}a_T=t^{-c}(-1)^{c-|T|}b(T).
\]
Every \(b(T)\) is a unit. The last assertion follows since the
maps factor through common simple summands over \(F\).
\end{proof}

Replacing \(h'\) by \(b^{-1}h'\) in the common coordinate algebra
normalizes the preceding calculation. For \(x,y\in R_c\) we then have
\[
 \chi_S\big((xh)(yh')\big)
 =(-1)^{r-|S|+c-|T|}t^{r-c}x(T)y(T),
 \qquad S=\iota_\beta(T).
\]
The scalar of this composite is zero off \(\Omega_\beta\).
The reverse composite has the same scalar at the common label and
vanishes elsewhere. These formulas determine the products through
this pair of vertices in opposite directions. The normalization
is made separately for each pair.

\begin{cor}\label{cor:triple}
Let \(P_i=P_A(\alpha_i)\), \(i=1,2,3\), have a common generic
type. Choose cyclic generators \(h_{ij}:P_j\to P_i\) for the
pairs \(12,23,13\) and write \(c_{ij}\) for their circle counts.
There is a unique \(z\in R_{c_{13}}\) with
\(h_{12}h_{23}=zh_{13}\). On a label \(\mu\) shared by \(P_1,P_3\),
\[
 \val z(\mu)=
 \begin{cases}
 (r-c_{12}-c_{23}+c_{13})/2,& K_F(\mu)\text{ occurs in }(P_2)_F,\\
 \infty,&\text{otherwise}.
 \end{cases}
\]
\end{cor}
\begin{proof}
Theorem~\ref{thm:lattice} gives existence and uniqueness.
Choose perfect symmetric forms on the three lifts. The adjoint
\(h_{ij}^\dagger\) generates the reverse Hom lattice, since
taking adjoints is an isomorphism and commutes with multiplication
by the common spectral scalars. On a type common to all three
lifts, compare the two expressions for the product of
\(h_{12}h_{23}\) with its adjoint. Lemma~\ref{lem:composition}
gives
\[
 (r-c_{12})+(r-c_{23})=2\val z(\mu)+(r-c_{13}).
\]
On other types the composite vanishes, as asserted.
\end{proof}

The corollary determines orders of composition coefficients.
A presentation by deformed diagram multiplication would also
require the unit factors for compatible choices of generators.

\section{Natural Jantzen-type filtrations}\label{sec:realize}

\subsection{The Jantzen sum formula}

Let \(P=T(\lambda)=P(\alpha)\), with \(\lambda=\alpha^{[r]}\),
and use the perfect form \(B_*\) of Lemma~\ref{lem:perfect}.
The order of a generic eigenvalue measures the contribution of
one Kac character to the sum of the positive steps.

\begin{theorem}\label{thm:sum}
Let \(B=B_p\) be a generically nondegenerate contravariant form
on \(P_A\), with \(p_S\) as in \eqref{eq:form}. Then
\begin{equation}\label{eq:sum}
 \sum_{d\ge1}\mchar J_B^dP
    =\sum_{S\in\Bset_r}\val(p_S)\mchar K(\alpha^S).
\end{equation}
In particular,
\begin{equation}\label{eq:rad-sum}
 \sum_{d\ge1}\mchar J_B^dP
 =\sum_{d\ge1}\mchar\rad^dP=r\mchar P
 \quad\Longleftrightarrow\quad
 \val(p_S)=r\quad\text{for all }S.
\end{equation}
\end{theorem}
\begin{proof}
Write \(M[\nu]\subseteq P_A\) for the space of weight
\(\nu+t\delta\). Distinct weights differ on some diagonal element
by a unit. Thus the weight spaces are mutually orthogonal and
\(B_*\) is perfect on each one. By \eqref{eq:smith}, a Smith
exponent \(a\) contributes one dimension in each of the steps
\(1,\ldots,a\). It follows that
\begin{align*}
 \sum_{d\ge1}\dim(J_B^dP)_\nu
 &=\val\det(B|_{M[\nu]})=\val\det(\Psi_p|_{M[\nu]})\\
 &=\sum_{S\in\Bset_r}\val(p_S)\dim K(\alpha^S)_\nu .
\end{align*}
The second line uses the generic decomposition and freeness
of the Kac weight spaces. Replacing \(B_*\) by another perfect
form multiplies the \(p_S\) by units and leaves the answer unchanged.

Set \(m_{\beta,j}=[\rad^jP/\rad^{j+1}P:L(\beta)]\).
By \eqref{eq:poly} we have \(m_{\beta,j}=m_{\beta,2r-j}\), whence
\[
 \sum_{d\ge1}[\rad^dP:L(\beta)]
 =\sum_{j=0}^{2r}j m_{\beta,j}
 =r\sum_{j=0}^{2r}m_{\beta,j}=r[P:L(\beta)] .
\]
The Kac flag in Theorem~\ref{thm:layers} and linear independence
of the Kac characters now give \eqref{eq:rad-sum}.
\end{proof}

Thus the sum formula singles out the tuples \(t^rv\) with
\(v\in\widetilde R^\times\), where \(\widetilde R=A^{\Bset_r}\).
They generate the conductor as an ideal of \(\widetilde R\).
For \(r>0\) the tuple with \(v=1\) gives \(t^rB_*\) and
\(J^1P=P\). To distinguish the individual steps we must compute
inverse images inside the lattices of Theorem~\ref{thm:lattice}.

\subsection{Products over the cups}

For \(\mathbf a=(a_1,\ldots,a_r)\in(A^\times)^r\) write
\(a_S=\prod_{i\in S}a_i\), so \(a_\varnothing=1\). Consider
\begin{equation}\label{eq:product}
 \Phi_{\mathbf a}=t^r\sum_S a_S\pi_S
   =\prod_{i=1}^r\big(t\id+(a_i-1)Z_i\big),\qquad
 B(\mathbf a)=B_*(\Phi_{\mathbf a}\,\cdot,\cdot).
\end{equation}
The product identity holds on each \(V_S\), since its \(i\)-th
factor acts by \(ta_i\) for \(i\in S\) and by \(t\) otherwise.
All these forms satisfy the same sum formula
\eqref{eq:rad-sum}. The next calculation determines exactly which
ones realize the radical series.

\begin{prop}\label{prop:circle}
One has \(J_{B(\mathbf a)}^dP=\rad^dP\) for all \(d\ge0\) if and
only if
\begin{equation}\label{eq:good}
 \bar a_{D_j^0}\ne\bar a_{D_j^1}
 \qquad(H_\beta\ne0,\ 1\le j\le c_\beta).
\end{equation}
If \(k\) of the \(c=c_\beta\) comparisons fail at a vertex, the
Smith exponents on \(\HA\) are
\[
 r-c+k+2s\quad\text{with multiplicity }2^k\binom{c-k}{s},
 \qquad 0\le s\le c-k.
\]
\end{prop}
\begin{proof}
Use the lattice of Theorem~\ref{thm:lattice}. A cap on a line contributes a
factor \(t\) or \(ta_i\). On circle \(j\) put \(a=a_{D_j^0}\),
\(b=a_{D_j^1}\), \(s_j=|D_j|\) and \(w=w_j\). The product over
its caps takes values \(t^{s_j}a,t^{s_j}b\) at \(w=0,t\).
It is therefore \(t^{s_j-1}f_j\), where \(f_j=at+(b-a)w\).
Writing \(m_f\) for multiplication by \(f\), we get
\begin{equation}\label{eq:factors}
 \Phi_{\mathbf a}|_{\HA}=a_{D_{\mathrm{line}}}t^{r-c}
                   \bigotimes_{j=1}^c m_{f_j}.
\end{equation}
Indeed the caps on lines contribute \(r-\sum_j s_j\) powers of
\(t\), and the circles contribute a further \(\sum_j(s_j-1)\).

For one circle suppress \(j\). In the basis \(1,w\) the matrix is
\[
 [m_f]=\begin{pmatrix}at&0\\ b-a&bt\end{pmatrix},
 \qquad w^2=tw .
\]
If \(b-a\) is a unit, let \(g=bt+(a-b)w\). Then
\[
 m_f(1)=f,\qquad m_f(g)=ab\,t^2,\qquad
 \bar g=(\bar a-\bar b)\bar w .
\]
Both \((1,g)\) and \((f,1)\) are integral bases, their determinants
being \(a-b\). Thus the exponents are \(0,2\), and the vector of
exponent two reduces to a nonzero multiple of \(\bar w\).
If \(b-a\in tA\), dividing the matrix by \(t\) gives an integral
matrix of determinant \(ab\in A^\times\). The exponents are now
\(1,1\).

The exponents add under tensor products. Their generating polynomial is
\[
 q^{r-c}(1+q^2)^{c-k}(2q)^k
 =\sum_{s=0}^{c-k}2^k\binom{c-k}{s}q^{r-c+k+2s}.
\]
This gives the stated multiplicities. For \(k=0\) the source vectors
\((\prod_{j\in I}g_j)h\) reduce to nonzero multiples of
\(\overline{w_Ih}\) and have exponents \(r-c+2|I|\). Hence
\eqref{eq:smith}, \eqref{eq:hom} and \eqref{eq:spans} give
\[
 e_\beta J_{B(\mathbf a)}^dP
 =\Span_\C\{\overline{w_Ih}\mid r-c+2|I|\ge d\}
 =\mathfrak n^{k_d}H_\beta=e_\beta\rad^dP .
\]
This also covers \(c=0\). If \(k>0\), at step \(r-c+1\) every
source vector survives, whereas the radical power omits
\(h_\varnothing\). Comparing all vertices proves the assertion.
\end{proof}

Distinct rational primes as the \(a_i\) give a solution on one
projective, by unique factorization. To obtain operators compatible
with maps between different projectives, the scalar on a common
simple must be independent of its occurrence.

The equalities excluded by \eqref{eq:good} cut out finitely many
proper subtori in the space of constant terms. Each is defined by a
primitive character, since the two sets of caps are disjoint and
their union is nonempty. On such a subtorus the contribution of a
failed comparison changes from \(1+q^2\) to \(2q\), preserving
the sum of the exponents. This gives a first instance of the
determinantal conditions of Section~\ref{sec:criterion}.

\subsection{An endomorphism natural on a block}

Fix an integral block \(\Lambda\) of atypicality \(r\). Let
\(\mathcal P_A(\Lambda)\) be the full additive category of finite
sums of the lifts \(P_A(\gamma)\), \(\gamma\in\Lambda\), and their
isomorphic copies. For an object \(M\) let \(\pi_\mu^M\) be the
projection onto the full \(K_F(\mu)\)-isotypic component of \(M_F\),
with value zero for an absent type. The height \(h(\mu)\) was
defined in \eqref{eq:z}.

\begin{theorem}\label{thm:naturality}
For an indeterminate \(u\) the operators
\begin{equation}\label{eq:theta}
 \Theta_M(u)=t^r\sum_{\mu\in\Lambda}u^{h(\mu)}\pi_\mu^M
       \in(\EndA M)[u,u^{-1}]
\end{equation}
satisfy \(f\Theta_M(u)=\Theta_N(u)f\) for every morphism \(f:M\to N\).
Each \(M\) admits a perfect symmetric contravariant form \(C_M\).
For any such choice and any \(u\in\C^\times\) of infinite order or
of finite order greater than \(m+n-1\), the form
\[
 B_{M,u}(v,w)=C_M(\Theta_M(u)v,w)
\]
is symmetric, contravariant and generically nondegenerate, and
\(J_{B_{M,u}}^d\bar M=\rad^d\bar M\) for every \(d\ge0\).
\end{theorem}
\begin{proof}
An orthogonal sum of the forms in Lemma~\ref{lem:perfect} gives
one choice of \(C_M\). Equation \eqref{eq:projector} proves
integrality of each \(t^r\pi_\mu^M\) on every summand. The generic
map \(f_F\) preserves isotypic components, which proves naturality
over \(F\). The equality descends coefficient by coefficient since
\(N\) is torsion-free.

Distinct generic types are orthogonal for \(C_M\), since they are
simple and self-dual. The operator is scalar on each full isotypic
component, even if the form pairs different copies of the same type.
Thus it is self-adjoint and generically invertible for \(u\ne0\).
By \eqref{eq:test} the defining condition is
\(\Theta_M(u)v\in t^dM\), independent of \(C_M\).
Naturality for inclusions and projections splits this condition
over any decomposition. Radical powers commute with finite sums,
so it suffices to take \(M=P_A\).

Set \(a_i=u^{d_i-\ell_i}\). By \eqref{eq:height},
\[
 \Theta_{P_A}(u)=u^{h(\alpha)}\Phi_{\mathbf a}.
\]
The scalar factor is a unit. To verify \eqref{eq:good}, order the
vertices of one circle as \(v_1<\cdots<v_{2b}\). On either side
of the number line they form a noncrossing perfect matching.
For an arc from \(v_i\) to \(v_j\), \(i<j\), all intervening
vertices of this circle are paired among themselves on that side.
Thus \(j-i\) is odd. Each arc joins opposite parities of indices,
so connectedness forces the two sets of \(\vee\)-positions to be
the odd-indexed and the even-indexed vertices.

Call the even-indexed choice orientation 1. With all other components
fixed, the change in height from orientation 0 to orientation 1 is
\begin{equation}\label{eq:gap}
 \Delta_j=\sum_{i\in D_j^1}(d_i-\ell_i)
         -\sum_{i\in D_j^0}(d_i-\ell_i)
         =\sum_{s=1}^b(v_{2s}-v_{2s-1})>0 .
\end{equation}
For the upper bound, each interval \([v_{2s-1},v_{2s}]\) is
covered by a cap of this circle. Indeed, the odd number of circle
vertices to the left of a cut in this gap forces a cap across it.
A cap cannot enclose a ray of \(\overline\alpha\). Consequently
every integer in the union of these disjoint intervals is either
one of the \(2r\) cap endpoints of \(\alpha\) or one of the
\(m+n-2r\) fixed symbols. Counting integers gives
\[
 \Delta_j+b\le m+n,\qquad 1\le\Delta_j\le m+n-1.
\]
Thus \(a_{D_j^1}/a_{D_j^0}=u^{\Delta_j}\ne1\), and
Proposition~\ref{prop:circle} applies.
\end{proof}

For fixed \(M\) the exact condition is \(u^{\Delta_j}\ne1\) for
the finitely many circles in the tests for its summands.
In particular, taking \(u=2\) and writing \(J_2^dP\) for the
resulting filtration gives
\[
 J_2^dP=\rad^dP=\soc^{2r+1-d}P\qquad(0\le d\le 2r+1).
\]
The proof also works over \(\C(u)[[t]]\), since all basis changes
in the circle calculation remain invertible there. Intersecting
the resulting steps with \(\bar M\) recovers its radical powers.

\subsection{Lefschetz operators on the circle factors}\label{sec:lefschetz}

The integer in \eqref{eq:gap} also has an interpretation in the
special fiber. For \(\mathbf n=(n_1,\ldots,n_r)\in\mathbb Z^r\)
take \(a_i=u^{n_i}\). At a vertex with \(c\) circles set
\[
 \delta_j(\mathbf n)=
 \sum_{i\in D_j^1}n_i-\sum_{i\in D_j^0}n_i,\qquad
 W_c=\C[y_1,\ldots,y_c]/(y_1^2,\ldots,y_c^2),\quad \deg y_j=1 .
\]
Here \(W_c\) is the reduction of \(R_c\) with \(y_j=\bar w_j\).
Its degree filtration on the cyclic module in \eqref{eq:lattice}
corresponds to radical degrees \(r-c+2k\). We use this auxiliary
grading on the circle algebra, so no identification of the individual
\(\bar Z_i\) with the diagram generators is required.

\begin{prop}\label{prop:lefschetz}
Suppose \(u\) has infinite order. Then \(B(\mathbf a)\) realizes
the radical series if and only if at every nonzero vertex the element
\[
 L_\beta=\sum_{j=1}^c\delta_j(\mathbf n)y_j
\]
satisfies hard Lefschetz, that is,
\[
 L_\beta^{\,c-2k}:(W_c)_k\xrightarrow{\ \sim\ }(W_c)_{c-k}
 \qquad(0\le k\le c/2).
\]
For \(n_i=d_i-\ell_i\), orienting as in \eqref{eq:gap} makes all
coefficients positive.
\end{prop}
\begin{proof}
The image of \(\sum_i n_i\bar Z_i\) in \(W_c\) is \(L_\beta\) by
the restrictions in Theorem~\ref{thm:lattice}. Its coefficients
are the derivatives at \(u=1\) of the ratios
\(a_{D_j^1}/a_{D_j^0}=u^{\delta_j(\mathbf n)}\).
Since \(u\) has infinite order, \eqref{eq:good} says exactly that
all these integers are nonzero.

If \(c>0\), the top power is
\(L_\beta^c=c!\big(\prod_j\delta_j(\mathbf n)\big)y_1\cdots y_c\),
which proves necessity. For sufficiency rescale the generators to
reduce to \(L=\sum_j y_j\). On the squarefree basis \(y_I\), let
\(U\) be multiplication by \(L\) and let
\(D y_I=\sum_{i\in I}y_{I\setminus\{i\}}\).
In \(DU-UD\) the replacements of one index by another cancel, so
\[
 [D,U]|_{(W_c)_k}=(c-2k)\id .
\]
Thus \(D,U,[D,U]\) give an \(\mathfrak{sl}_2\)-action. On each
irreducible string the lowering operator \(U\) identifies opposite
weight spaces by the indicated power. This proves the assertion,
including \(c=0\). Positivity follows from \eqref{eq:gap}.
\end{proof}

In cohomological degrees \(2k\), \(W_c\) is the cohomology ring
of \((\mathbb P^1)^c\), and the positive coefficients describe
an ample class. The proof uses the elementary Lefschetz action
on this ring. At roots of unity one must retain the actual
comparisons \eqref{eq:good}, since a nonzero derivative at \(1\)
does not exclude a later equality of the two products.

\subsection{The center of the category of projective lifts}\label{sec:center}

Let \(\mathcal I\) be the ordered set of active integers in
\(\Lambda\). A label \(\mu\) is determined by its \(r\)-element
subset \(X(\mu)=A_\mu\cap B_\mu\) of \(\mathcal I\). The fixed
symbols give a constant \(h_0\) such that
\(h(\mu)=h_0+\sum_{x\in X(\mu)}x\).
Write \(Z_A\) for the even center of \(U(\g)\otimes_\C A\).
For a finite set \(\Gamma\subseteq\Lambda\) let
\(I_\Gamma\) be the annihilator in \(Z_A\) of the direct sum
of the \(P_A(\alpha)\) with \(\alpha\in\Gamma\).
We use the completion
\[
 \widehat Z_\Lambda=\varprojlim_{\Gamma\ {\rm finite}}Z_A/I_\Gamma .
\]
It records agreement on finite sets of objects, including all
orders in \(t\).

\begin{theorem}\label{thm:center}
The action of central elements induces isomorphisms
\begin{align}
 \widehat Z_\Lambda
 &\simeq\operatorname{End}(\id_{\mathcal P_A(\Lambda)})\notag\\
 &\simeq\{f:\Lambda\to A\mid
 (f(\alpha^S))_{S\subseteq[r]}\in R_\alpha
 \text{ for all }\alpha\in\Lambda\},\label{eq:center}
\end{align}
where \(R_\alpha=\EndA P_A(\alpha)\) is embedded by \eqref{eq:order}.
For fixed \(u\in\C^\times\), the family \(\Theta(u)\) corresponds to
\(f(\mu)=t^ru^{h(\mu)}\). If \(r>0\) and \(u\ne1\), this family
does not come from a single element of \(Z_A\).
\end{theorem}
\begin{proof}
A natural endomorphism acts on an indecomposable lift by an
element of \(R_\alpha\). For two occurrences of the same generic
simple, a nonzero intertwiner between them becomes integral after
multiplication by a power of \(t\), by \eqref{eq:base}.
Naturality forces equality of the two scalars. Every label occurs
on its own lift. Conversely any function on the right of
\eqref{eq:center} gives integral operators which commute with all
morphisms over \(F\), hence over \(A\). Inclusions and projections
determine their action on sums. This proves the second isomorphism.

We prove that every such function is represented on each finite
set of objects by one central element. Fix a consecutive interval
\(I\) of \(N\ge2r\) active positions containing all the paired
positions of the generic labels in question. For \(D\subseteq I\)
put \(X_D(X)=\ind_{\{D\subseteq X\}}\) on the \(r\)-subsets of \(I\).
For \(x\in I\) choose a polynomial taking value \(1\) at \(x\)
and zero at the other positions of \(I\). Using it as the divided
difference in the proof of Lemma~\ref{lem:center} gives a central
element with character \(tX_{\{x\}}\) on this finite set of labels.
Here the fixed contribution \(b(f)\) of \eqref{eq:HC} is subtracted
on the whole block. Products therefore give
\(t^{|D|}X_D\).

We claim that for \(0\le j<r\) the restriction of \(f_j=[t^j]f\)
to the \(r\)-subsets of \(I\) belongs to
\begin{equation}\label{eq:slice}
 \Span_\C\{X_D\mid D\subseteq I,\ |D|=j\}.
\end{equation}
Indeed, at a label \(\alpha\) with at least \(j+1\) cups entirely
in \(I\), take any \(j+1\) of them, indexed by \(E\). The coefficient
of \(t^j\) in \eqref{eq:admiss} gives
\[
 \sum_{S\subseteq E}(-1)^{|E|-|S|}f_j(\alpha^S)=0 .
\]
All terms except \(f_j(\alpha)\) have greater height and still
belong to the interval. Downward induction on height shows that
the space of functions satisfying these relations has dimension
at most the number of words with at most \(j\) internal cups.

This number is \(\binom Nj\). To see this, scan from right to left,
with steps \(+1\) for \(\vee\) and \(-1\) for \(\wedge\).
Pairing inside \(I\) is unaffected by vertices outside it,
since the algorithm pairs neighbors before any more distant
pair across them. The maximum partial sum, including zero, counts
the \(\vee\)'s left unpaired within \(I\). Indeed a \(\vee\) uses an available
\(\wedge\) to its right whenever possible, and a new maximum occurs
exactly when none is available. At most \(j\) internal cups means
that the walk reaches \(r-j\). Reflect the steps through the first
visit to \(r-j\), changing the number of \(\vee\)'s from \(r\)
to \(j\). The inverse reflects up to the first visit to \(-(r-j)\),
which exists since \(2j-N\le -(r-j)\).

Each function \(X_D\) in \eqref{eq:slice} satisfies all the
relations, since at least one of the \(j+1\) disjoint cups avoids
\(D\). They are independent. In the notation of the proof of
Proposition~\ref{prop:lefschetz}, the map from degree \(j\)
to degree \(r\) in \(W_N\) given by \(U^{r-j}/(r-j)!\) has these
functions as columns. It is injective by hard Lefschetz since
\(j\le r\le N-j\). This proves \eqref{eq:slice}.

We have now realized each \(t^jf_j\) for \(j<r\) by central
elements on the interval. The remaining function lies in
\(t^r A^{\binom Nr}\), generated over \(A\) by \(t^rX_D\) with
\(|D|=r\). This includes the case \(r=0\). Agreement of the generic
scalars is agreement of the integral actions. The resulting classes
modulo \(I_\Gamma\) are unique and compatible as \(\Gamma\) grows,
which proves the first isomorphism.

Finally keep \(r-1\) paired positions fixed and let the last one
be an integer \(x\) tending to \(+\infty\). For large \(x\) the
highest weight coordinates are affine functions of \(x\). The
coefficient of \(t^r\) in any ordinary central character is then
polynomial in \(x\), by projection onto the Cartan part in the
triangular decomposition of \(U(\g)\). For \(\Theta(u)\) this
coefficient is a nonzero constant times \(u^x\). If a nonzero
polynomial satisfied \(p(x+1)=u p(x)\) for all large integers,
its leading coefficient would force \(u=1\).
\end{proof}

There is also a choice of scalars for which a single ordinary
central element works on the entire block.

\begin{cor}\label{cor:ordinary-center}
Fix \(\zeta\in\C\) transcendental over \(\mathbb Q\).
Some element of \(Z_A\) acts on every generic type of \(\Lambda\)
by the scalar
\[
 t^r\prod_{x\in X(\mu)}(x+\zeta).
\]
Composing any perfect symmetric contravariant form with this
operator realizes the radical series on every object of
\(\mathcal P_A(\Lambda)\).
\end{cor}
\begin{proof}
For \(1\le k\le r\) use the divided difference \((s+\zeta)^k\)
in Lemma~\ref{lem:center}, subtract the fixed contribution and
multiply by \(t^{k-1}\). This realizes the power sums
\(p_k=\sum_{x\in X(\mu)}(t(x+\zeta))^k\).
Newton's recursion \(j e_j=\sum_{k=1}^j(-1)^{k-1}e_{j-k}p_k\),
with \(e_0=1\), gives the required central element \(e_r\).
On \(P_A(\alpha)\), divide by the unit \(\prod_i(\ell_i+\zeta)\).
The parameters in \eqref{eq:product} are then
\(a_i=(d_i+\zeta)/(\ell_i+\zeta)\).
At a circle the two orientations choose different subsets of its
vertices. The corresponding products of the linear polynomials
\(s+x\) are distinct by unique factorization over \(\mathbb Q\),
and remain distinct at \(s=\zeta\). No factor vanishes there.
Proposition~\ref{prop:circle} and the direct sum argument of
Theorem~\ref{thm:naturality} finish the proof.
\end{proof}

\subsection{Restriction to Kac sections}\label{sec:Kac}

For a Kac module write \(b_\mu\) for the contravariant form on
\(K_A(\mu)\) normalized to have value one on a fixed primitive
highest vector. Use \(K^j(\mu)\) for its filtration
\eqref{eq:defJ}, extended by \(K^j(\mu)=K(\mu)\) for \(j\le0\).
The following argument recovers the endpoint of this filtration
directly from \eqref{eq:projector}.

\begin{lemma}\label{lem:highest}
The highest Kac submodule is saturated and satisfies
\[
 K_A(\lambda)=P_A\cap V_{[r]},\qquad
 B_*|_{K_A(\lambda)}=\varepsilon b_\lambda,\quad
 \varepsilon\in A^\times .
\]
The largest Smith exponent of \(b_\lambda\) is \(r\).
\end{lemma}
\begin{proof}
By \eqref{eq:height} and Lemma~\ref{lem:flag} the first nonzero
term in the integral flag is \(K=K_A(\lambda)\). Its quotient is
free, so \(K\) is saturated and equals the indicated intersection.
The weight space of weight \(\lambda+t\delta\) is a single free
line. Perfection and weight orthogonality give it unit norm on a
primitive generator. Uniqueness of the normalized highest weight
form gives the restriction.

Let \(b:K\to D_A K\) be the Gram map of the restriction and
\(\pi=\pi_{[r]}\). Restriction from \(D_A P_A\) onto \(D_A K\)
is surjective. By perfection and generic orthogonality,
\(D_A K=b_F(\pi P_A)\). Therefore
\[
 t^d\pi\in R\ \Longleftrightarrow\ t^d\pi P_A\subseteq K
 \ \Longleftrightarrow\ t^d D_A K\subseteq b(K).
\]
The least such \(d\) is the largest Smith exponent of \(b\), and
equals \(r\) by Theorem~\ref{thm:order}.
\end{proof}

The denominator computation gives another proof of the Kac
filtration theorem of Su and Zhang \cite[Theorems~3.2 and 3.6]{SZ1},
using rigidity of cell modules.

\begin{prop}\label{prop:kac-rad}
For every \(\mu\) in this block and \(j\ge0\),
\(K^j(\mu)=\rad^j K(\mu)\).
\end{prop}
\begin{proof}
The preceding lemma applies to every highest weight in the block,
so \(K^{r+1}=0\) and \(K^r\ne0\). The Loewy length of \(K(\mu)\)
is \(r+1\). Indeed the cup degrees in the cell module are at most
\(r\), and the reverse matching of \(\mu\) supplies a diagram
of degree \(r\). The head is in degree zero and the grading is
the radical grading by \cite[Corollary~6.7]{BS2}. On the \(j\)-th step the pairing
\(t^{-j}b_\mu(v,w)\bmod t\), computed on lifts in \(N_j(b_\mu)\),
is well defined, since changing either lift by a multiple of \(t\)
changes the scaled value by a multiple of \(t\). Its radical is the
next step. Indeed a symmetric matrix over \(A\) admits an orthogonal
basis. A least-order off-diagonal entry gives a diagonal entry of
that order by adding the two vectors if necessary, since \(2\) is
a unit. Split off this vector by integral orthogonal projection and
repeat. In such a basis \eqref{eq:smith} leaves a nondegenerate
pairing exactly on the directions of exponent \(j\).

Every layer is therefore self-dual. Since the Kac module is
multiplicity-free \cite[Theorem~5.2]{BS1}, a simple submodule of a
layer pairs nondegenerately with itself. Otherwise it would also
occur in the quotient by that submodule, by duality. Splitting off
one simple at a time proves semisimplicity of the layers. Rigidity
of Kac modules \cite[Theorem~6.6 and Corollary~6.7]{BS2} now gives
\[
 \rad^j K(\mu)\subseteq K^j(\mu)
 \subseteq\soc^{r+1-j}K(\mu)=\rad^j K(\mu)
 \quad(0\le j\le r+1).
\]

\end{proof}

\begin{cor}\label{cor:Kac}
Write \(J^iP\) for the filtration of Theorem~\ref{thm:naturality}.
Denote the Kac layers by \(K_j(\mu)=K^j(\mu)/K^{j+1}(\mu)\), with
\(K_j(\mu)=0\) for \(j<0\).
On the graded flag of Theorem~\ref{thm:layers}\textup{(i)},
equivalently on the reduction of the integral flag with the same
height order by Lemma~\ref{lem:flag-comparison}, the filtration induces
\(K^{i-|S|}(\alpha^S)\) on the section indexed by \(S\).
In particular
\[
 J^iP/J^{i+1}P\simeq\bigoplus_{S\subseteq[r]} K_{i-|S|}(\alpha^S).
\]
For \(J_{\mu\nu}(q)=\sum_{j\ge0}[K_j(\mu):L(\nu)]q^j\) one has
\begin{equation}\label{eq:cartan}
 \sum_{i\ge0}[J^iP/J^{i+1}P:L(\nu)]q^i
   =\sum_\mu J_{\mu\alpha}(q)J_{\mu\nu}(q).
\end{equation}
\end{cor}
\begin{proof}
If \(M'\subset M\) are successive graded flag terms, then
\[
 \frac{(M\cap J^iP)+M'}{M'}=(M/M')_{\ge i}
 \simeq K(\alpha^S)_{\ge i-|S|}=K^{i-|S|}(\alpha^S)
\]
after forgetting the shift, by \eqref{eq:rad} and the Kac result.
The induced flag on a semisimple layer splits. Taking multiplicities
gives \(\sum_S q^{|S|}J_{\alpha^S,\nu}(q)\).
By \cite[Theorems~5.1--5.2]{BS1} the coefficient
\(\sum_{S:\alpha^S=\mu}q^{|S|}\) is \(J_{\mu\alpha}(q)\).
\end{proof}

Applying Theorem~\ref{thm:sum} to the positive steps in
Corollary~\ref{cor:Kac} gives
\[
 \sum_{S\subseteq[r]}\sum_{j\ge1}\mchar K^j(\alpha^S)
   =\sum_{S\subseteq[r]}(r-|S|)\mchar K(\alpha^S).
\]
Indeed each shift contributes \(|S|\) additional full copies of
its Kac character.

\subsection{The Andersen pairing}\label{sec:Andersen}

There are two ways to filter maps from a Kac module to a tilting
module. One uses the order of a composition, as in the constructions
of Andersen and Soergel \cite{An,So}. The other requires the image
of a map to lie in a prescribed submodule. We compute the shift
between them for the present deformation.

For \(M\in\mathcal P_A(\Lambda)\) and \(\mu\in\Lambda\) put
\[
 E_\mu(M)=\HomA(K_A(\mu),M),\qquad
 E'_\mu(M)=\HomA(M,D_AK_A(\mu)).
\]
Let \(\kappa_\mu:K_A(\mu)\to D_AK_A(\mu)\) be the Gram map of
the normalized Kac form \(b_\mu\). It generates the corresponding
Hom space over \(A\), by generic simplicity and its value on the
highest line. Define the pairing and its filtration by
\begin{align}
 gf&=\langle f,g\rangle_\mu\,\kappa_\mu,\quad
      f\in E_\mu(M),\quad g\in E'_\mu(M),\notag\\
 \mathcal A_\mu^k(\bar M)&=
 \im\!\left(\{f\in E_\mu(M)\mid
      \langle f,E'_\mu(M)\rangle_\mu\subseteq t^kA\}
       \longrightarrow\Homg(K(\mu),\bar M)\right).
 \label{eq:And-def}
\end{align}

\begin{theorem}\label{thm:andersen}
For \(P_A=P_A(\alpha)\), the two spaces in the pairing vanish
unless \(\mu=\alpha^S\). In that case both are free of rank one,
and their pairing has image \(t^{r-|S|}A\). For every
\(M\in\mathcal P_A(\Lambda)\) and \(k\ge0\),
\begin{equation}\label{eq:And}
 \mathcal A_\mu^k(\bar M)
 =\Homg(K(\mu),\rad^{r+k}\bar M)
 =\Homg(K(\mu),J_B^{r+k}\bar M)
\end{equation}
whenever \(B\) realizes the radical series. The inclusions into
\(\bar M\) identify the spaces on the right with subspaces of
the same Hom space.
\end{theorem}
\begin{proof}
For \(M=P_A\) the rank assertion follows by extending scalars
to \(F\). The Hom spaces are finite free, being submodules of
finite free \(A\)-modules. Reduction commutes with \(E'_\mu\)
by \eqref{eq:base} and with \(E_\mu\) by duality and
Lemma~\ref{lem:perfect}. Assume \(\mu=\alpha^S\).

Use the reverse pairing procedure of Section~\ref{sec:projectives}
to find the unique label \(\beta\) with \(\beta^{[r]}=\mu\).
Write \(Q=P_A(\beta)\), let \(i:K_A(\mu)\hookrightarrow Q\)
be its highest Kac submodule, and choose a perfect symmetric
form \(C_Q\) on \(Q\). The map
\(\rho=D_A(i)b_{C_Q}:Q\to D_AK_A(\mu)\) satisfies
\(\rho i=\varepsilon\kappa_\mu\) for a unit \(\varepsilon\)
by Lemma~\ref{lem:highest}. Choose
\(h:Q\to P_A\) lifting \(h_\varnothing\) and take
\(h':P_A\to Q\) to be its adjoint for \(C_Q,B_*\).

The restriction
\[
 \Homg(\bar Q,P)\longrightarrow\Homg(K(\mu),P)
\]
is onto since \(P=I(\alpha)\). It is \(\Endg P\)-linear, and
its source is generated by \(\bar h\). Hence \(\bar h\bar i\)
is nonzero in the one-dimensional target. Thus \(hi\) is a basis
of \(E_\mu(P_A)\). By duality \(\rho h'\) is a basis of
\(E'_\mu(P_A)\), and \(h'\) is a cyclic generator in the reverse
direction. If \(c\) is the circle count for \(Q,P_A\),
Lemma~\ref{lem:composition} gives
\[
 (\rho h')(hi)=\chi_\mu(h'h)\,\varepsilon\kappa_\mu,\qquad
 \val\chi_\mu(h'h)=r-c ,
\]
where \(\chi_\mu\) denotes the scalar on the common type \(K_F(\mu)\).

It remains to determine \(c\) and the depth of the image.
In the graded realization, \(\bar h\) has degree \(r-c\) by
\eqref{eq:degree}. The inclusion \(\bar i\) has degree \(r\)
when \(K(\mu)\) has its head in degree zero, by
Lemma~\ref{lem:flag-comparison}. Thus \(\bar h\bar i\) has degree
\(2r-c\). Its image contains the simple socle \(L(\alpha)\)
of \(P\) in degree \(2r\). In \(K(\mu)\) this constituent occurs
only in degree \(|S|\) by \cite[Theorem~5.2]{BS1}. Comparing these
degrees gives \(c=|S|\). As \(K(\mu)\) is generated in degree
zero, its image starts in degree \(2r-|S|\). Therefore
\[
 \Homg(K(\mu),\rad^d P)\ne0
 \quad\Longleftrightarrow\quad d\le 2r-|S|.
\]
Putting \(d=r+k\) gives precisely the condition
\(k\le r-|S|\) from the pairing. This proves \eqref{eq:And}
for \(P_A\). For a finite sum the two Hom spaces decompose by
summands and the composition pairing is the sum of the component
pairings. Testing against maps supported on one summand at a time
gives the equality on the sum.
Changing a chosen lift by an isomorphism inducing the identity
on its special fiber transports both Hom lattices and preserves
their composition pairing. Such an isomorphism exists by the proof
of Lemma~\ref{lem:lift}. A unit change in the normalization of
\(\kappa_\mu\) also preserves every step.
\end{proof}

The order of the pairing in \eqref{eq:And-def} uses the entire
second Hom space. A different operation would require a lift
\(f:K_A(\mu)\to P_A\) to have image in \(N_d(B_{P_A,u})\).
Indeed \(\Theta_{P_A}(u)f=t^ru^{h(\mu)}f\). For a primitive \(f\)
this last condition holds exactly for \(d\le r\), while \(\bar f\)
maps into \(J^{2r-|S|}_{B_{P_A,u}}P\). The thresholds differ for
\(|S|<r\). This explains why the projectivity hypothesis in
\eqref{eq:lift-image} matters.

\subsection{Arbitrary complex weights}\label{sec:complex}

\begin{cor}\label{cor:complex}
Every finite-dimensional tilting module \(T\) for \(\mg\) over
\(\C\), semisimple over \(\g_0\), has an \(A\)-free deformation
\(M\) with a symmetric, generically nondegenerate contravariant
form \(B\) satisfying \(J_B^dT=\rad^dT\) for all \(d\ge0\).
\end{cor}
\begin{proof}
The sum of the weight spaces in each coset of the root lattice
is a submodule. Each Kac module and its dual lie in one coset,
so projection to a coset preserves both flag conditions.
Take a representative
\((a_1,\ldots,a_m\mid b_1,\ldots,b_n)\)
occurring in the coset. Even integrability gives
\(a_i-a_1,b_j-b_1\in\mathbb Z\). All weights in the coset
differ by integral tuples.

If \(a_1+b_1\in\mathbb Z\), twisting by
\(-a_1\operatorname{str}\) makes the entire coset integral
since its entries become \(a_i-a_1,b_j+a_1\).
On homogeneous weight vectors of integral weight \(\nu\),
the difference between parity and the sum of the last \(n\)
entries of \(\nu\) is invariant modulo two under the root
operators. The two resulting summands satisfy the parity
convention of Section~\ref{sec:projectives} up to parity change.
Decompose each into blocks and apply Theorem~\ref{thm:naturality}.
The character used in the twist is fixed by \(\tau\), and
changing all parities simultaneously preserves evenness and
contravariance of the form. Untwisting and restoring parities
therefore transports the construction and the radical series.

If \(a_1+b_1\notin\mathbb Z\), every odd factor \(\xi_i-\eta_j\)
in the coset belongs to \(a_1+b_1+\mathbb Z\) and is nonzero.
The Kac modules are simple by the typicality criterion \cite{Kac}.
The splitting argument of Lemma~\ref{lem:flag} applies at \(t=0\):
heights in this coset differ by integers, so they can be compared
after a common translation. Thus a Kac flag splits. On the sum
of the lifts of its sections the orthogonal sum of the normalized
Kac forms is perfect, since it is nondegenerate modulo \(t\).
Both first steps vanish. Finally take the orthogonal sum over
the finitely many cosets.
\end{proof}

\section{The locus of forms realizing the radical series}\label{sec:criterion}

Fix the indecomposable lift \(P_A\) and the perfect form \(B_*\).
We call a tuple \(p\) \emph{admissible} when it satisfies
\eqref{eq:admiss} and identify it with \(\Psi_p\in R\).
By Theorem~\ref{thm:order}, the integral forms are exactly the
\(B_p\) for admissible \(p\). Set \(\widetilde R=A^{\Bset_r}\).

If some \(p_S=0\), a nonzero vector of \(V_S\) can be scaled into
\(P_A\setminus tP_A\). Its reduction lies in every \(J^d_{B_p}P\).
Thus a form realizing the radical series has full support. By
\eqref{eq:rad-sum} it then has the form
\[
 p=t^r v,\qquad v\in\widetilde R^\times.
\]
Conversely, every such tuple belongs to the conductor and is
admissible. We determine which of these tuples give the required
submodules. Throughout this section the entries \(a_S=v_S(0)\) can be chosen
independently for different \(S\).

\subsection{Matrices on the sets of orientations}

For \(H_\beta\ne0\) put \(c=c_\beta\) and abbreviate
\(a(T)=a_{\iota_\beta(T)}\) for \(T\subseteq[c]\), and similarly
for \(v\). Define
\begin{equation}\label{eq:C}
 C_\beta(a)_{K,I}=
 \sum_{I\subseteq T\subseteq[c]\setminus K}
 (-1)^{c-|K|-|T|}a(T)
 \qquad(K,I\subseteq[c]).
\end{equation}
Order rows and columns by increasing cardinality, breaking ties
in the same way. Write \(C_{\beta,\le k}(a)\) for the submatrix
with \(|K|,|I|\le k\). For \(c=0\) the matrix consists of the
sole common value. For \(c=1\), with \(a_0,a_1\) the two values,
\[
 C_\beta(a)=\begin{pmatrix}a_1-a_0&a_1\\a_0&0\end{pmatrix}.
\]

To derive \eqref{eq:C} from the Hom lattice, put
\[
 D=\diag(t^{|I|})_I,\quad V_{T,I}=\ind_{\{I\subseteq T\}},
 \quad Q_{K,I}=\ind_{\{I=[c]\setminus K\}}.
\]
The basis \(u_I=w_Ih\) in \eqref{eq:lattice} has evaluation
matrix \(VD\). Use \(u_{[c]\setminus K}\) as the target basis,
with evaluation matrix \(VDQ\). The matrix \(M_\beta\) of
postcomposition by \(\Psi_p\) satisfies
\[
 (VDQ)M_\beta=t^r\diag(v(T))_T VD.
\]
Since \(QD^{-1}=t^{-c}DQ\), we obtain
\begin{equation}\label{eq:weighted}
 M_\beta=t^{r-c}D C_\beta(v)D,\qquad
 C_\beta(v)=QV^{-1}\diag(v(T))_T V.
\end{equation}
Subset inversion gives
\((V^{-1})_{J,T}=(-1)^{|J|-|T|}\ind_{\{T\subseteq J\}}\),
which yields \eqref{eq:C}. The determinant
\(\det Q\prod_T v(T)\) of \(C_\beta(v)\) is a unit. Complementing
the target index puts the same weights on both sides of this factor.

\subsection{Weighted elimination}

We isolate the linear algebra needed to recover subspaces from
elementary divisors. It works for arbitrary block sizes and strictly
increasing integral weights.

\begin{lemma}\label{lem:elim}
Let \(A^N=\bigoplus_{j=0}^s U_j\), where \(U_j\) is a coordinate
block of rank \(n_j>0\). Fix integers \(0\le d_0<\cdots<d_s\) and
\(b\ge0\), and set
\[
 D=\bigoplus_{j=0}^s t^{d_j}I_{n_j},\qquad M=t^bDCD,
 \qquad C\in\operatorname{GL}_N(A).
\]
Let \(C_{\le k}\) be the leading block on \(\bigoplus_{j\le k}U_j\).
The following conditions are equivalent.
\begin{enumerate}[(i)]
\item Every \(\det C_{\le k}\) is a unit.
\item For each \(d\ge0\), the image of \(M^{-1}(t^d A^N)\) in
\(\C^N\) is \(\bigoplus_{b+2d_j\ge d}\bar U_j\).
\item The Smith exponents are \(b+2d_j\) with multiplicities \(n_j\).
\end{enumerate}
\end{lemma}
\begin{proof}
Assume (i). Block elimination gives \(C=LBU\), where \(L,U\)
are lower and upper block unitriangular and \(B=\bigoplus_j B_j\)
with \(B_j\in\operatorname{GL}_{n_j}(A)\). Indeed, at the first
pivot \(A_0\) one uses
\[
 \begin{pmatrix}A_0&F_0\\G_0&E_0\end{pmatrix}
 =
 \begin{pmatrix}1&0\\G_0A_0^{-1}&1\end{pmatrix}
 \begin{pmatrix}A_0&0\\0&E_0-G_0A_0^{-1}F_0\end{pmatrix}
 \begin{pmatrix}1&A_0^{-1}F_0\\0&1\end{pmatrix}.
\]
Each leading determinant of the Schur complement is the corresponding
leading determinant of \(C\) divided by \(\det A_0\). All subsequent
pivots are therefore invertible over \(A\). Now
\begin{equation}\label{eq:factored}
 M=(DLD^{-1})\bigg(\bigoplus_{j=0}^s t^{b+2d_j}B_j\bigg)(D^{-1}UD).
\end{equation}
The strict lower blocks on the left are \(t^{d_i-d_j}L_{ij}\)
for \(i>j\). The strict upper blocks on the right are
\(t^{d_j-d_i}U_{ij}\) for \(i<j\). Both factors reduce to the
identity. In particular the change of source fixes every reduced
vector. The middle factor has inverse image
\(\bigoplus_j t^{\max(0,d-b-2d_j)}U_j\), proving (ii).
Successive differences of the dimensions in (ii) give (iii)
by \eqref{eq:smith}.

For the converse let \(\omega_1\le\cdots\le\omega_N\) be the list
of weights \(d_j\) repeated \(n_j\) times. Write the Smith exponents
as \(e_1\le\cdots\le e_N\). The ideal of the minors of size \(l\)
is invariant under invertible row and column operations. Computing
it in Smith bases and then in the given bases gives
\begin{align}
 \sum_{i=1}^l e_i
 &=\min_{|\mathcal I|=|\mathcal J|=l}
 \bigg(bl+\sum_{i\in\mathcal I}\omega_i+
 \sum_{j\in\mathcal J}\omega_j+
 \val\det C_{\mathcal I,\mathcal J}\bigg)\notag\\
 &\ge\sum_{i=1}^l(b+2\omega_i).
 \label{eq:minorbound}
\end{align}
See also \cite[Theorem~2.4]{Stan}. Under (iii) equality holds
for each \(l\). At \(l=\sum_{j=0}^k n_j\) the only row and column
sets minimizing the two weight sums are both the entire initial
segment through block \(k\). Hence \(\val\det C_{\le k}=0\).
\end{proof}

\subsection{The determinant criterion}

For a tuple \(a\in(\C^\times)^{\Bset_r}\) consider the conditions
\begin{equation}\label{eq:dettest}
 \det C_{\beta,\le k}(a)\ne0
 \qquad(H_\beta\ne0,\ 0\le k\le c_\beta).
\end{equation}
They are unchanged by multiplying all entries by the same nonzero
scalar. Let \(\mathcal U_\alpha\) be the open subset they define
in the torus \(a_\varnothing=1\).

\begin{theorem}\label{thm:criterion}
For an admissible \(p\), the equality \(J_{B_p}^dP=\rad^dP\) holds
for every \(d\ge0\) if and only if \(p=t^r v\) for
\(v\in\widetilde R^\times\) and \(a=v(0)\) satisfies
\eqref{eq:dettest}. The test is independent of the order and names
of the orientations. The set \(\mathcal U_\alpha\) is nonempty.
\end{theorem}
\begin{proof}
The kernel argument and the sum formula reduce the proof to
\(p=t^r v\). By \eqref{eq:hom} and \eqref{eq:weighted}, the step at
\(\beta\) is the reduced inverse image in Lemma~\ref{lem:elim} with
\(b=r-c\), \(d_j=j\) and \(n_j=\binom cj\). By
\eqref{eq:target} and \eqref{eq:spans} the desired subspace is
\[
 e_\beta\rad^dP=
 \Span_\C\{\bar u_I\mid r-c+2|I|\ge d\}.
\]
Thus equality at this vertex for every \(d\) is equivalent to
invertibility of all the leading blocks over \(A\). Reduction gives
\eqref{eq:dettest}. The condition at each vertex is intrinsic, and
the vertices together detect equality of submodules. Finally the
points \(a_S=u^{h(\alpha^S)-h(\alpha)}\) for real \(u>1\) belong to
\(\mathcal U_\alpha\) by Theorem~\ref{thm:naturality}.
\end{proof}

There are only finitely many relevant vertices since
\(\dim H_\beta=[P:L(\beta)]\). To list them for \(r>0\), fix
\(\mu=\alpha^S\), number the active vertices consecutively and
let \(l,h_0\) be the extreme \(\vee\)-positions of \(\mu\) in this
numbering. A cup of \(\beta\) has length at most \(2r-1\), since
it encloses at most \(r-1\) complete cups. One endpoint must be a
\(\vee\) of \(\mu\), so all left endpoints lie in \([l-2r+1,h_0]\).
Choose \(r\) such endpoints as the \(\vee\)-positions of \(\beta\),
draw its cups and retain the choices for which each cup has opposite
labels in \(\mu\). This uses all \(r\) occurrences of \(\vee\), so
every ray has the required label. Repeating over \(S\) exhausts the
vertices. For \(r=0\) only \(\alpha\) occurs.

\begin{cor}\label{cor:extremal}
Suppose \(p=t^r v\) with \(v\in\widetilde R^\times\). For every
simple \(L(\beta)\) and every integer \(s\ge1\) one has
\begin{equation}\label{eq:partialsum}
 \sum_{d=1}^s [J_{B_p}^dP:L(\beta)]
 \ \ge\ \sum_{d=1}^s [\rad^dP:L(\beta)] .
\end{equation}
If \(\dim J_{B_p}^dP=\dim\rad^dP\) for all \(d\), then
\(J_{B_p}^dP=\rad^dP\) for all \(d\).
\end{cor}
\begin{proof}
At a nonzero vertex take \(e_i,\omega_i,b,N\) from the proof of
Lemma~\ref{lem:elim} applied to \(M_\beta\). By \eqref{eq:smith}
the left side of \eqref{eq:partialsum} is
\[
 \sum_{i=1}^N\min(s,e_i)
 =\min_{0\le l\le N}\bigg(\sum_{i=1}^l e_i+(N-l)s\bigg).
\]
Replacing \(e_i\) by \(b+2\omega_i\) gives the right side, so
\eqref{eq:minorbound} proves the inequality. If dimensions agree
at every step, summing the differences in \eqref{eq:partialsum}
with positive weights \(\dim L(\beta)\) gives zero. Each difference
therefore vanishes. Taking consecutive differences in \(s\)
recovers the dimensions at each vertex, hence the Smith exponents
in Lemma~\ref{lem:elim}(iii). Part (ii) of that lemma gives the
claimed equality of submodules.
\end{proof}

\subsection{Pairings and complementary determinants}

For \(I\subseteq[c]\) let \(X_I(T)=\ind_{\{I\subseteq T\}}\).
These functions are a basis of \(\C^{\Bset_c}\). Put
\(W_{\beta,k}=\Span_\C\{X_I\mid |I|\le k\}\) and define a symmetric pairing
\begin{equation}\label{eq:moment}
 \langle f,g\rangle_a=
 \sum_{T\subseteq[c]}(-1)^{c-|T|}a(T)f(T)g(T).
\end{equation}
The entry \eqref{eq:C} is
\(\langle\prod_{j\in K}(X_{\{j\}}-1),X_I\rangle_a\).
The first argument equals \(X_K\) plus terms of smaller degree.
Thus \(\det C_{\beta,\le k}(a)\) is precisely the Gram determinant
of \eqref{eq:moment} on \(W_{\beta,k}\) in its monomial basis. In particular
the criterion asks for nondegeneracy on every \(W_{\beta,k}\). It imposes
no Hodge--Riemann signature condition.

For product parameters the determinants have a closed form.
Suppose \(c\ge1\) and \(a(T)=a(\varnothing)\prod_{j\in T}\rho_j\).
Put \(n=\sum_{i=0}^k\binom ci\) and \(m=\sum_{i=0}^{k-1}\binom{c-1}i\),
with an empty sum equal to zero. Then
\begin{equation}\label{eq:prodminor}
 \det C_{\beta,\le k}(a)=
 a(\varnothing)^n\prod_{j=1}^c
 (-\rho_j)^m(\rho_j-1)^{\binom{c-1}k}.
\end{equation}
Indeed, after extracting \(a(\varnothing)\), the pairing factors
into two-point pairings with weights \(-1,\rho_j\).
For \(\rho_j\ne1\) the functions \(1\) and
\(X_{\{j\}}-\rho_j/(\rho_j-1)\) are orthogonal, with squared norms
\(\rho_j-1\) and \(-\rho_j/(\rho_j-1)\). Their products give a
unitriangular change of basis on \(W_{\beta,k}\). Exactly \(m\) of the
\(n\) basis elements use the second function in position \(j\),
and \(n-2m=\binom{c-1}k\). Polynomial continuation allows
\(\rho_j=1\) as well. With
\(\rho_j=\bar a_{D_j^1}/\bar a_{D_j^0}\) in the notation of
\eqref{eq:product}, this recovers the circle criterion.

\begin{prop}\label{prop:reciprocal}
Write \(a^{-1}\) for componentwise inversion. With the empty
determinant equal to one, for \(0\le k\le c=c_\beta\) we have
\begin{equation}\label{eq:reciprocal}
 \det C_{\beta,\le k}(a)=
 \det C_\beta(a)\,\det C_{\beta,\le c-k-1}(a^{-1}).
\end{equation}
In particular \(\mathcal U_\alpha\) is stable under inversion.
For \(p=t^r v\), \(v\in\widetilde R^\times\), let \(p^\vee=t^r v^{-1}\).
Then \(\Psi_{p^\vee}=t^{2r}\Psi_p^{-1}\) on the generic fiber and
\begin{equation}\label{eq:orthodual}
 (J_{B_p}^dP)^{\perp_{\bar B_*}}=J^{2r+1-d}_{B_{p^\vee}}P
 \qquad(0\le d\le2r+1).
\end{equation}
\end{prop}
\begin{proof}
By \eqref{eq:weighted} we have
\(C_\beta(a)^{-1}=Q C_\beta(a^{-1}) Q\).
For an invertible matrix \(C\) and a principal index set \(I\),
Jacobi's identity gives
\(\det C_{I,I}=\det C\,\det(C^{-1})_{I^c,I^c}\).
Indeed this follows by taking the Schur complement when \(C_{I,I}\)
is invertible and then by clearing denominators. The complement
of the indices of size at most \(k\) consists of subsets of size
at least \(k+1\). Applying \(Q\) to both rows and columns takes
these to the subsets of size at most \(c-k-1\), with no sign.
This gives \eqref{eq:reciprocal}.

Both operators are integral by the conductor formula. For lifts
\(x\in N_d(B_p)\), \(y\in N_{2r+1-d}(B_{p^\vee})\), self-adjointness gives
\[
 t^{2r}B_*(x,y)=B_*(\Psi_p x,\Psi_{p^\vee}y)\in t^{2r+1}A .
\]
This proves orthogonality. A Smith exponent \(e\) of \(\Psi_p\)
corresponds to the exponent \(2r-e\) of \(\Psi_{p^\vee}\) by
interchanging source and target Smith bases. The dimensions in
\eqref{eq:orthodual} therefore agree by \eqref{eq:smith}.
\end{proof}

\section{Isometry classes of contravariant forms}\label{sec:isometry}

All isometries are even, \(A\)-linear and \(\g\)-equivariant. We
first classify the forms on an indecomposable lift. We then give
tests for arbitrary finite sums, where the endomorphism algebra may
be noncommutative.

\subsection{Units and multiplicative differences}

For an admissible tuple \(p\) put \(\supp p=\{S\mid p_S\ne0\}\).
On this support write \(p_S=t^{e_S}v_S\), with \(e_S=\val(p_S)\)
and \(v_S\in A^\times\). The additive differences in \eqref{eq:admiss}
test membership in \(R\). For units their multiplicative counterparts
are more convenient. For \(v\in\widetilde R^\times\) put
\begin{equation}\label{eq:mult}
 b_E(v)=\prod_{S\subseteq E}v_S^{(-1)^{|E|-|S|}},\qquad
 v_S=\prod_{E\subseteq S}b_E(v).
\end{equation}
The inverse formula follows by summing the exponents of each \(v_T\)
over \(T\subseteq E\subseteq S\).

\begin{lemma}\label{lem:units}
Every unit of \(R\) is a square. A tuple \(q\in\widetilde R^\times\)
belongs to \(R^\times\) if and only if
\begin{equation}\label{eq:unit}
 b_E(q)\equiv1\pmod {t^{|E|}}\qquad(\varnothing\ne E\subseteq[r]).
\end{equation}
\end{lemma}
\begin{proof}
The maximal ideal \(\mathfrak m\) of \(R\) satisfies
\(\mathfrak m^{r+1}\subseteq tR\) since
\(\mathfrak n^{r+1}=0\). Write a unit as \(a(1+x)\) with
\(a\in\C^\times\) and \(x\in\mathfrak m\). The binomial series for
\((1+x)^{1/2}\) converges in the finite free \(A\)-module \(R\).
Choosing a square root of \(a\) proves the first assertion.

Write \(X_E(S)=\ind_{\{E\subseteq S\}}\) on \(\Bset_r\). An element
of \(R\) with one unit coordinate is a unit, since all residues
agree. Under \eqref{eq:unit}, each \(1+(b_E(q)-1)X_E\) is a unit of
\(R\) by \eqref{eq:inverse}. Multiplying over nonempty \(E\) and
then by \(q_\varnothing\) recovers \(q\).

For necessity, start with \(q/q_\varnothing\in R^\times\) and
remove these factors in order of increasing \(|E|\). Before
removing the factor for \(E\), the remaining tuple has value one
on each proper subset of \(E\) and value \(b_E(q)\) on \(E\).
Its \(E\)-difference is \(b_E(q)-1\), divisible by \(t^{|E|}\)
by \eqref{eq:admiss}. Thus the factor itself is a unit of \(R\),
and the induction continues.
\end{proof}

\subsection{Principal ideals and the normalization}

The normalization of \(R\) in \(R_F\) is \(\widetilde R\).
Indeed \(\widetilde R\) is finite over \(A\), and integrality over
\(R\) implies integrality over \(A\) in each coordinate. Set
\[
 N_r=\sum_{\varnothing\ne E\subseteq[r]}(|E|-1).
\]
Thus \(N_0=0\) and \(N_r=(r-2)2^{r-1}+1\) for \(r\ge1\).
We use \(\mathbb G_m,\mathbb G_a\) for the multiplicative and
additive algebraic groups over \(\C\).

\begin{theorem}\label{thm:classes}
The following statements hold for \(P_A\).
\begin{enumerate}[(i)]
\item Two forms \(B_p,B_{p'}\) are isometric precisely when
\(pR=p'R\). For full support a complete set of invariants is
\begin{equation}\label{eq:invariants}
 (e_S)_{S\in\Bset_r},\qquad
 \big(b_E(v)\bmod t^{|E|}\big)_{\varnothing\ne E\subseteq[r]} .
\end{equation}
\item For \(p=t^r v\), \(v\in\widetilde R^\times\), the isometry
classes are parametrized by the group
\begin{equation}\label{eq:unitquotient}
 \widetilde R^\times/R^\times
 \ \simeq\prod_{\varnothing\ne E\subseteq[r]}
 (A/t^{|E|}A)^\times
 \ \simeq\mathbb G_m^{\,2^r-1}\times\mathbb G_a^{\,N_r},
\end{equation}
where the right side denotes complex points.
\item The classes realizing the radical series form the nonempty
open subset \(\mathcal U_\alpha\times\C^{N_r}\) in normalized
leading coordinates. Its dimension is
\begin{equation}\label{eq:dimension}
 (2^r-1)+N_r=\operatorname{length}_A(\widetilde R/R)
 =\sum_{E\subseteq[r]}|E|.
\end{equation}
Every such class has a representative restricting to \(t^r b_\lambda\)
on \(K_A(\lambda)\). If \(r>0\) there are infinitely many classes
with this restriction.
\end{enumerate}
\end{theorem}
\begin{proof}
All elements of \(R\) are self-adjoint for \(B_*\). For
\(X\in R^\times\) commutativity gives
\[
 B_p(Xx,Xy)=B_*(X^2\Psi_p x,y).
\]
By Lemma~\ref{lem:units} the orbit of \(p\) is \(pR^\times\).
In a local ring equal principal ideals have associate generators
even for zero divisors. Indeed, if \(p'=xp\) and \(p=yp'\ne0\),
then \((1-yx)p=0\). A nonunit \(x\) would make \(1-yx\) a unit.
The zero ideal gives only the zero form. For full support, the
ratio can be a unit only when the orders agree. In that case
\eqref{eq:unit} applied to \(v'/v\) gives \eqref{eq:invariants}.

For (ii), every \(t^r v\) is admissible. The homomorphism
\(v\mapsto(b_E(v)\bmod t^{|E|})_{E\ne\varnothing}\) has kernel
\(R^\times\) and is onto by the inverse formula in \eqref{eq:mult}.
For \(r>0\) put \(\mathfrak f=t^r\widetilde R\). The conductor is
contained in the radicals of both rings. Reduction of their unit
groups is surjective with common kernel \(1+\mathfrak f\), giving
\[
 \widetilde R^\times/R^\times
 \simeq(\widetilde R/\mathfrak f)^\times/(R/\mathfrak f)^\times.
\]
The multiplicative inversion formulas are regular on these
finite-dimensional groups. A regular section is obtained by lifting
each truncated unit to its polynomial representative and applying
\eqref{eq:mult} with \(b_\varnothing=1\).
For a unit \(b\bmod t^k\), the coordinates
\[
 b(0),\qquad [t^j]\log\big(b/b(0)\big)\quad(1\le j<k)
\]
give the algebraic group isomorphism
\((A/t^kA)^\times\simeq\mathbb G_m\times\mathbb G_a^{k-1}\).
Here \([t^j]\) denotes coefficient extraction. Both the logarithm
and its inverse exponential truncate to polynomials on the
nilpotent ideal. For \(r=0\) the quotient is trivial.

For (iii) multiply by a scalar unit to impose \(v_\varnothing=1\).
The constants \(b_E(a)\), \(E\ne\varnothing\), are equivalent to
the normalized leading values \(a_S\) by \eqref{eq:mult}.
Theorem~\ref{thm:criterion} restricts exactly these coordinates.
More explicitly, choose any \(a\in\mathcal U_\alpha\) and
\(\eta_{E,j}\in\C\), and put
\[
 b_E^0=b_E(a)\exp\bigg(\sum_{j=1}^{|E|-1}\eta_{E,j}t^j\bigg),\qquad
 p_S=t^r\prod_{\varnothing\ne E\subseteq S} b_E^0.
\]
This gives one representative for each class. Under these
coordinates the duality \eqref{eq:orthodual} acts by
\((a,\eta)\mapsto(a^{-1},-\eta)\). Formula \eqref{eq:smith-order}
gives \eqref{eq:dimension}, equal to \(r2^{r-1}\) for \(r\ge1\).
Each nonempty \(E\) contributes one leading and \(|E|-1\) higher
parameters, exactly the length of the corresponding cyclic summand.

By Lemma~\ref{lem:highest} the highest restriction is
\(t^r\varepsilon v_{[r]}b_\lambda\). Rescaling by
\((\varepsilon v_{[r]})^{-1}\) stays in the same class. For \(r>0\)
the singleton coordinates in \(a_S=u^{h(\alpha^S)-h(\alpha)}\)
separate all real \(u>1\) by \eqref{eq:height}.
\end{proof}

\begin{cor}\label{cor:fixed}
Two isometric forms realizing the radical series and restricting to
\(t^r b_\lambda\) admit a unique isometry fixing \(K_A(\lambda)\)
pointwise.
\end{cor}
\begin{proof}
The ratio of Gram operators is a unit of \(R\) with value one
on \(V_{[r]}\). Choose its square root \(X\) with value one there,
changing the sign if necessary. This gives the required isometry.
Any other such isometry \(Y\) has the same square by full support.
Since \(X+Y\) has value two on \(V_{[r]}\), it is a unit. Thus
\((X-Y)(X+Y)=0\) implies \(X=Y\).
\end{proof}

\subsection{Forms with a generic kernel}

For \(\varnothing\ne D_0\subseteq\Bset_r\) define
\[
 \mathcal L_j(D_0)=\Span_\C\{X_E|_{D_0}\mid |E|\le j\}
   \subseteq\C^{D_0}.
\]
Thus \(\mathcal L_0(D_0)\) consists of constants and
\(\mathcal L_j(D_0)=\C^{D_0}\) for \(j\ge r\). On \(D_0=\supp p\)
write \(a_S=v_S(0)\) and
\(\ell_{j,S}=[t^j]\log(v_S/a_S)\).
Write \(\ell_j=(\ell_{j,S})_{S\in D_0}\).

\begin{theorem}\label{thm:support}
For nonempty support a complete set of isometry invariants is
\begin{equation}\label{eq:partial}
 D_0,\quad(e_S)_{S\in D_0},\quad
 [a]\in(\C^\times)^{D_0}/\C^\times,\quad
 [\ell_j]\in\C^{D_0}/\mathcal L_j(D_0)\quad(1\le j<r),
\end{equation}
where the scalar action is diagonal. For given nonnegative integral
orders choose representatives \(a,\ell_j\), and define
\[
 p_S^0=
 \begin{cases}
 t^{e_S}a_S\exp\big(\sum_{1\le j<r}\ell_{j,S}t^j\big),&S\in D_0,\\
 0,&S\notin D_0.
 \end{cases}
\]
The data occur precisely when \(p^0\) satisfies \eqref{eq:admiss}
on the full set \(\Bset_r\). This test is independent of the
representatives. Empty support gives only the zero form.
\end{theorem}
\begin{proof}
The image of \(R\) under restriction to \(D_0\) is
\[
 R_{D_0}=\bigg\{\sum_{j\ge0}t^jf_j\ \biggm|
 f_j\in\mathcal L_j(D_0)\text{ for all }j\bigg\}.
\]
Indeed \(Z_E\) restricts to \(t^{|E|}X_E|_{D_0}\). Conversely,
expanding the \(f_j\) in their respective spanning families gives
\[
 f_j=\sum_{|E|\le j}c_{jE}X_E|_{D_0},\qquad
 \sum_E\bigg(\sum_{j\ge|E|}c_{jE}t^{j-|E|}\bigg)Z_E
 \longmapsto\sum_{j\ge0}t^jf_j .
\]

Since \(X_E X_H=X_{E\cup H}\), we have
\(\mathcal L_i(D_0)\mathcal L_j(D_0)\subseteq\mathcal L_{i+j}(D_0)\).
For \(x=\sum_{j\ge1}t^jf_j\in R_{D_0}\), the coefficient of \(t^s\)
in any power \(x^k\) is a sum of products with total index \(s\),
and vanishes for \(k>s\). Thus the ordinary formal series for
\(\log(1+x)\) and \(\exp(x)-1\) preserve \(R_{D_0}\cap tA^{D_0}\).
A tuple of units on \(D_0\) extends to a unit of \(R\) exactly when
it has a common nonzero constant and, after division by this
constant, its logarithmic coefficients lie in the indicated
spaces. Indeed, any integral extension is a unit since
\(D_0\ne\varnothing\).

Isometry forces the supports and orders to agree. On the common
support apply the extension test to \(v'/v\). The constants of
this ratio agree precisely when \([a']=[a]\). Its normalized
logarithm has coefficients \(\ell'_j-\ell_j\), with no conditions
for \(j\ge r\). This proves completeness by Theorem~\ref{thm:classes}(i).
Any two candidate tuples with the same data differ on \(D_0\)
by the restriction of a unit of \(R\). Multiplying their zero
extensions by this unit relates them on the entire set, even
before testing integrality. Thus it suffices to test \(p^0\).
\end{proof}

\subsection{Forms on finite direct sums}\label{sec:sums}

For a finite sum \(M\) of projective lifts put \(E=\EndA M\).
Forms can have cross terms and need not be symmetric. Fix a perfect
symmetric contravariant form \(C\) on \(M\) and let \(G=b_C^{-1}b_B\).
We distinguish a test on truncated matrices for the radical series
from a test on the integral solution module for isometry.

Let \(L\) be the Loewy length of \(\bar M\). On \(M/t^d M\)
let \(G_d\) be induced by \(G\), and let
\(p_d:M/t^d M\to\bar M\) and \(\rho_d:\bar M\to\bar M/\rad^d\bar M\)
be the quotient maps. By \eqref{eq:test}, \(J_B^d\bar M=p_d(\ker G_d)\).
For every \(1\le d\le L\) test
\[
 \begin{aligned}
 \rankop\binom{G_d}{\rho_d p_d}&=\rankop G_d,\\
 \rankop\binom{G_d}{p_d}&=\rankop G_d+\dim_\C\rad^d\bar M .
 \end{aligned}
\]
All ranks are over \(\C\). The first condition tests inclusion,
the second equality of dimensions, since stacking a map \(T\)
below \(G_d\) increases rank by \(\dim T(\ker G_d)\).
At \(d=L\) the target radical power is zero. Thus the tests suffice
for all \(d\) and use only \(G\bmod t^L\).

For isometry let \(B'\) be a second form. Let \(\mathcal S\subset E^2\)
be the module of solutions to the linear equations
\begin{equation}\label{eq:linear}
 B(Xx,y)=B'(x,Zy),\qquad B(x,Xy)=B'(Zx,y)\quad(x,y\in M).
\end{equation}
Write \(\mathcal S_0\) for its image on \(\bar M\). Compute this
space by reducing generators of the kernel over \(A\). Solving
only the reduced equations can give extra solutions, as the
single equation \(tx=0\) illustrates.

\begin{prop}\label{prop:sums}
The forms \(B,B'\) are isometric if and only if
\((\bar X,\bar Z)\mapsto\det(\bar X)\det(\bar Z)\) does not vanish
identically on \(\mathcal S_0\).
\end{prop}
\begin{proof}
An isometry \(B(Xx,Xy)=B'(x,y)\) gives the solution \((X,X^{-1})\).
Conversely, over the infinite residue field a nonzero determinant
polynomial provides a solution lifting to \(X,Z\in E^\times\).
We adapt the square-root argument of \cite{BFMS}. Put
\(T=X^{-1}Z^{-1}\) and \(B_X(x,y)=B(Xx,Xy)\).
Substituting \(Z^{-1}y\) for \(y\) in the first equation and
\(Z^{-1}x\) for \(x\) in the second gives
\[
 B_X(x,Ty)=B'(x,y)=B_X(Tx,y).
\]
Hence every element in the \(t\)-adic closure of \(A[T]\) is
self-adjoint for \(B_X\), even if this form is degenerate.

There is a polynomial \(f\in\C[s]\) with \(f(\bar T)^2=\bar T\).
For each power \((s-\lambda)^m\) in the minimal polynomial,
truncate the Taylor expansion of a square root at \(\lambda\ne0\)
modulo that power and use the Chinese remainder theorem.
Then \(W_0=f(T)\) is invertible and \(W_0^{-1}\in A[T]\) by
Cayley--Hamilton. Since \(TW_0^{-2}-1\) is divisible by \(t\),
\[
 W=W_0\sum_{j\ge0}\binom{1/2}{j}(TW_0^{-2}-1)^j
\]
converges in \(E\) and \(W^2=T\). Thus
\(B(XWx,XWy)=B_X(x,W^2y)=B'(x,y)\).
\end{proof}

A special family on repeated copies also admits a description by
finite-dimensional groups. Take \(M=P_A^{\oplus k}\) with
\(C=B_*^{\oplus k}\). The adjoint on \(E=\operatorname{Mat}_k(R)\)
is transpose. Consider the symmetric forms with
\(G=t^r H\), \(H=H^{\mathsf T}\in\operatorname{GL}_k(\widetilde R)\).
Their integrality follows entrywise from the conductor. Write \(\mathfrak f=t^r\widetilde R\) as above.

\begin{cor}\label{cor:repeated}
For \(r>0\) the isometry classes in this family are in bijection with
\[
 \operatorname{O}_k(\widetilde R/\mathfrak f)
 \backslash\operatorname{GL}_k(\widetilde R/\mathfrak f)
 /\operatorname{GL}_k(R/\mathfrak f),
\]
where the orthogonal group preserves the identity matrix.
For \(r=0\) the family has a single class.
\end{cor}
\begin{proof}
Each component of \(H\) is a unimodular symmetric matrix over
\(A\). A vector of nonzero norm modulo \(t\) lifts to one of unit
norm. Splitting off such vectors and taking square roots of the
diagonal units gives \(H=Y^{\mathsf T}Y\) over \(\widetilde R\).
Changing \(Y\) on the left by an orthogonal matrix accounts for
exactly the choices of factorization. An isometry acts on the right
by \(\operatorname{GL}_k(R)\). This proves the claim for \(r=0\)
and gives the double cosets before reduction for \(r>0\).

The kernel of reduction on \(\operatorname{GL}_k(\widetilde R)\)
lies in \(\operatorname{GL}_k(R)\). Both general linear groups
surject onto their reductions since \(\mathfrak f\) lies in the
respective radicals. To lift an orthogonal matrix, take any lift
\(Y\) and replace it by \(Y(Y^{\mathsf T}Y)^{-1/2}\), using the
binomial series at the identity. This is an orthogonal lift with
unchanged reduction. Reduction therefore gives the stated bijection.
\end{proof}

\section{Examples in atypicalities one and two}\label{sec:examples}

\subsection{A four-dimensional tilting module}\label{sec:rankone}

Take \(\g=\gl(1\mid1)\), \(\alpha=(a\mid-a)\), \(a\in\mathbb Z\).
Write \(e=E_{12}\), \(f=E_{21}\) and let \(v\) generate \(Q_A(\alpha)\)
with weight \((a+t\mid-a)\). Put \(w=fev\). Since \(ef+fe=t\id\)
and \(e^2=f^2=0\), the action in the basis \((v,ev,fv,w)\) is
\[
 \begin{array}{c|cccc}
   &v&ev&fv&w\\ \hline
 e &ev&0&tv-w&tev\\
 f &fv&w&0&0
 \end{array}
\]
Use the same letters on reduction. In the special fiber \(ef=-fe\). The ideal generated by \(e,f\)
in the image of the enveloping algebra has cube zero, since diagonal
factors can be commuted past \(e,f\) and every product of three
odd generators vanishes. The quotient is generated by the images
of commuting semisimple diagonal operators. Hence the head is the line generated by
the image of \(v\), giving \(Q_A(\alpha)=P_A(\alpha)\) up to
isomorphism, and
\[
 \rad P=\Span_\C\{ev,fv,w\},\qquad \rad^2P=\C w,\qquad\rad^3P=0 .
\]
The highest Kac submodule is \(Aev\oplus Aw\).
By induction there is a unique endomorphism \(X\) taking \(v\)
to \(w\). It sends \(ev,fv,w\) to \(tev,0,tw\), respectively.
Thus \(X^2=tX\). The generic summands have bases \((tv-w,fv)\)
and \((ev,w)\), on which \(X\) acts by \(0,t\), so \(X=Z_1\).

Weight orthogonality and contravariance give a perfect form with
\(B_*(v,v)=0\) and \(B_*(v,w)=1\). For \(s\in\C^\times\) take the
Gram operator \(s^{-1}(t\id+(s-1)X)\). The respective Gram matrices
of the perfect and the resulting forms are
\[
 G_*=\begin{pmatrix}
 0&0&0&1\\0&1&0&0\\0&0&-1&0\\1&0&0&t
 \end{pmatrix},\qquad
 G_s=\begin{pmatrix}
 (s-1)/s&0&0&t\\0&t&0&0\\0&0&-t/s&0\\t&0&0&t^2
 \end{pmatrix}.
\]
In particular, \(B_*(fv,fv)=B_*(v,tv-w)=-1\) and
\(B_*(w,w)=B_*(ev,tev)=t\). All \(G_s\) restrict to
\(\diag(t,t^2)\) on the highest Kac submodule, and
\(\det G_s=t^4/s^2\).

For \(s\ne1\), replace \(w\) by \(w'=w-stv/(s-1)\).
The Gram matrix becomes
\[
 \diag\big((s-1)/s,t,-t/s,-t^2/(s-1)\big),\qquad \bar w'=\bar w .
\]
For \(s=1\) it is \(tG_*\). Thus the positive steps are
\[
 \begin{array}{c|ccc}
 &J^1P&J^2P&J^3P\\ \hline
 s\ne1 &\rad P&\C w&0\\
 s=1 &P&0&0
 \end{array}
\]
Both rows give the same sum of characters. The spectral pair is
\((t/s,t)\), so the invariant in \eqref{eq:invariants} is \(s\).
Even among the forms giving the first row, distinct \(s\) yield
nonisometric forms.

The shift in Theorem~\ref{thm:andersen} can also be seen directly.
The inclusion of the highest section has image
\(\Span_\C\{ev,w\}\) in \(\rad P\), and its generating vector
has unit norm for \(B_*\). For the other Kac module the primitive
map sends its highest vector to \(tv-w\), which is killed by
\(e\) and has norm \(-t\) for \(B_*\). Its reduction has image
\(\C w=\rad^2P\), since \(f(tv-w)=t fv\). The pairing orders
are \(0,1\), and the two images start in degrees \(1,2\).

\smallskip
\noindent\textit{Two copies.}
For a direct sum of two copies, write \(\Phi_s=t\id+(s-1)X\).
The Gram operators
\[
 G=\begin{pmatrix}\Phi_2&\Phi_3\\0&\Phi_3\end{pmatrix},
 \qquad G'=\begin{pmatrix}\Phi_2&\id\\0&\Phi_3\end{pmatrix}
\]
relative to \(G_*\oplus G_*\) have the same determinant.
Both operators have a nonzero upper off-diagonal block and a zero
lower one. Hence neither is self-adjoint. The associated forms
are nonsymmetric, as allowed in Section~\ref{sec:sums}.
Subtracting the second block row from the first diagonalizes \(G\)
without changing the inverse images in \eqref{eq:test}. It gives the
radical series. For \(G'\), however, \(\bar X^2=0\) gives
\(\ker\bar G'=\{(x,-\bar Xx)\mid x\in P\}\), of dimension four,
whereas \(\dim\rad(P\oplus P)=6\).

\subsection{Nested cups and the intermediate determinant}

In the principal block of \(\gl(2\mid2)\) denote a weight by its
two \(\vee\)-positions \(a<b\). The corresponding highest weight
is \((b,a+1\mid-a-1,-b)\), of height \(a+b+1\).
Take \(\alpha=(-1,0)\) and \(\lambda=(1,2)\) in this notation.
We write \(K_{a,b}\) and \(P_{a,b}\) for the corresponding Kac
module and projective cover. The outer cup \((-1,2)\) and inner
cup \((0,1)\) change height by three and one, respectively. Each reversal raises the degree of a
Kac section by one, as shown in Figure~\ref{fig:cups}.

For consecutive left endpoints \(b=a+1\) the cups are
\((a,a+3),(a+1,a+2)\). Otherwise they are
\((a,a+1),(b,b+1)\). The table lists all solutions \(\beta\) of
\(\mu=\beta^U\) for each \(\mu=\alpha^S\), obtained from these two
rules. The last three columns list the possible starting labels
\(\beta\) by \(|U|\). The rows are in the order of
Figure~\ref{fig:cups}.
\begin{center}
\renewcommand{\arraystretch}{1.18}
\begin{tabular}{@{}ccccc@{}}
\toprule
 \(S\)& \(\mu=\alpha^S\)& \(|U|=0\)& \(|U|=1\)& \(|U|=2\)\\
\midrule
 \(\varnothing\)&\((-1,0)\)&\((-1,0)\)&\((-2,0)\)&\((-3,-2)\)\\
 \(\{1\}\)&\((0,2)\)&\((0,2)\)&\((-1,0),\,(-1,2),\,(0,1)\)&\((-1,1)\)\\
 \(\{2\}\)&\((-1,1)\)&\((-1,1)\)&\((-2,-1),\,(-2,1),\,(-1,0)\)&\((-2,0)\)\\
 \(\{1,2\}\)&\((1,2)\)&\((1,2)\)&\((0,2)\)&\((-1,0)\)\\
\bottomrule
\end{tabular}
\end{center}
Counting with the shift \(|S|\) in \eqref{eq:layers} gives
\[
 (1+q+q^2)+2q(1+3q+q^2)+q^2(1+q+q^2)
   =1+3q+8q^2+3q^3+q^4 .
\]
The five coefficients are the composition lengths of the layers.
The two even factors of the inducing module both have dimension
\(b-a\). The exterior algebra on \(\g_{-1}\) has dimension \(16\),
so \(\dim K_{a,b}=16(b-a)^2\) and
\(\dim P=16+64+64+16=160\). The sum of the dimensions of
the positive radical powers is \(320\).

Take \(p=t^2v\) with unit entries and let
\((x,y,z,w)=(\bar v_\varnothing,\bar v_{\{1\}},\bar v_{\{2\}},
\bar v_{\{1,2\}})\). Only \(\alpha\) has two circles. At this
vertex \eqref{eq:C} gives
\[
 C_\alpha(\bar v)=\begin{pmatrix}
 x-y-z+w&w-y&w-z&w\\
 z-x&0&z&0\\
 y-x&y&0&0\\
 x&0&0&0
 \end{pmatrix}.
\]
The determinants of orders \(1,3,4\) are respectively
\begin{align*}
 D_0&=x-y-z+w,\\
 D_1&=-yzD_0+z(w-y)(y-x)+y(w-z)(z-x)
 \\    &
 =xyzw(x^{-1}-y^{-1}-z^{-1}+w^{-1}),\\
 D_2&=xyzw .
\end{align*}
In particular \(D_1(x,y,z,w)=xyzw\,D_0(x^{-1},y^{-1},z^{-1},w^{-1})\)
is the case \(c=2,\ k=1\) of \eqref{eq:reciprocal}.
Collecting the occurrences of each vertex across the four rows
gives the following tests. The entries in the third column
are the leading values attached to the common Kac labels.
\begin{center}
\renewcommand{\arraystretch}{1.12}
\begin{tabular}{@{}cccc@{}}
\toprule
 \(\beta\)&\(c_\beta\)&Common values&Required nonzero factors\\
\midrule
 \((-1,0)\)&2&\(x,y,z,w\)&\(D_0,\ D_1,\ D_2\)\\
 \((-2,0)\)&1&\(x,z\)&\(x-z\)\\
 \((-1,1)\)&1&\(y,z\)&\(y-z\)\\
 \((0,2)\)&1&\(y,w\)&\(y-w\)\\
\bottomrule
\end{tabular}
\end{center}
The six remaining vertices each occur once and have no circle.
Their tests hold automatically, as do the full determinants at
all vertices, since \(x,y,z,w\) are nonzero. Hence
Theorem~\ref{thm:criterion} becomes
\begin{equation}\label{eq:two}
 J_{B_p}^dP=\rad^dP\ \text{for all }d
 \quad\Longleftrightarrow\quad D_0D_1(x-z)(y-z)(y-w)\ne0 .
\end{equation}

The tuple \((1,2,2,4)\) passes every test at \(\alpha\) but fails
at \((-1,1)\). Conversely \((1,2,3,-6)\) passes the three
one-circle tests and has \(D_0=-10\), yet \(D_1=0\). In the latter
case take \(v\) constant. To detect the extra vector in the third step,
apply \eqref{eq:weighted} to obtain
\[
 \begin{pmatrix}
 -10&-8t&-9t&-6t^2\\
 2t&0&3t^2&0\\
 t&2t^2&0&0\\
 t^2&0&0&0
 \end{pmatrix}
 \begin{pmatrix}-6t\\3\\4\\0\end{pmatrix}
 =\begin{pmatrix}0\\0\\0\\-6t^3\end{pmatrix}.
\]
Consequently \(3\bar u_{\{1\}}+4\bar u_{\{2\}}\in e_\alpha J^3_{B_p}P\),
while \(e_\alpha\rad^3P=\C\bar u_{\{1,2\}}\).
This verifies directly that the middle determinant cannot be omitted.

\subsection{Higher coefficients and a missing summand}

Take \(p(\xi)=t^2(1,2,3,6(1+\xi t))\) with \(\xi\in\C\).
The leading tuple gives \(D_0=2\), \(D_1=12\), and
\((x-z,y-z,y-w)=(-2,-1,-4)\). Thus it passes \eqref{eq:two}
for every \(\xi\).
Its three unit invariants are
\[
 \frac{v_{\{1\}}}{v_\varnothing}\bmod t=2,\qquad
 \frac{v_{\{2\}}}{v_\varnothing}\bmod t=3,\qquad
 \frac{v_{\{1,2\}}v_\varnothing}{v_{\{1\}}v_{\{2\}}}
       \equiv1+\xi t\pmod{t^2}.
\]
Thus the forms are pairwise nonisometric, even after normalizing
the highest restriction. Only \(\xi=0\) gives an isometry class
represented by \eqref{eq:product}, since a product has last invariant
one.

For \(p=t^2(1,2,3,0)\) the restrictions of
\(1,X_{\{1\}},X_{\{2\}}\) to its three-point support form a basis
of all functions there. Theorem~\ref{thm:support} leaves no higher
invariant. The generic kernel is \(V_{\{1,2\}}\), whose intersection
with \(P_A\) is \(K_A(\lambda)\) by Lemma~\ref{lem:highest}. Thus
every step contains \(K(\lambda)\), although \(\rad^5P=0\).

\clearpage
\section*{Statements and Declarations}

\noindent\textbf{Funding.}
This work was supported by the National Natural Science Foundation of
China (Grant Nos.~12671036 and~12471027) and the Natural Science
Foundation of Shanghai (Grant No.~24ZR1471900).

\medskip\noindent\textbf{Competing interests.}
The authors declare that they have no competing financial or non-financial
interests relevant to this work.

\medskip\noindent\textbf{Data availability.}
No datasets were generated or analysed in this theoretical study.

\medskip\noindent\textbf{Use of generative AI.}
During the preparation of this manuscript, the authors used ChatGPT (OpenAI) to discuss mathematical arguments and to assist with the drafting and editing of the text, including the presentation of proofs. All mathematical statements, arguments, calculations and references were independently checked by the authors, who take full responsibility for the final manuscript.


\begin{thebibliography}{99}

\bibitem{An}
Andersen, H.~H.: Filtrations and tilting modules.
Ann. Sci. \'Ecole Norm. Sup. (4) \textbf{30}, 353--366 (1997)

\bibitem{BW}
Barmeier, S., Wang, Z.: \(A_\infty\) deformations of extended
Khovanov arc algebras and Stroppel's conjecture.
Adv. Math. \textbf{485}, article 110733 (2026)

\bibitem{BFMS}
Belitskii, G.~R., Futorny, V., Muzychuk, M., Sergeichuk, V.~V.:
Congruence of matrix spaces, matrix tuples, and multilinear maps.
Linear Algebra Appl. \textbf{609}, 317--331 (2021)

\bibitem{BLPPW}
Braden, T., Licata, A., Phan, C., Proudfoot, N., Webster, B.:
Localization algebras and deformations of Koszul algebras.
Selecta Math. (N.S.) \textbf{17}, 533--572 (2011)

\bibitem{Br}
Brundan, J.: Kazhdan--Lusztig polynomials and character formulae
for the Lie superalgebra \(\mg\).
J. Amer. Math. Soc. \textbf{16}, 185--231 (2003)

\bibitem{BS1}
Brundan, J., Stroppel, C.: Highest weight categories arising from
Khovanov's diagram algebra I: cellularity.
Mosc. Math. J. \textbf{11}, 685--722 (2011)

\bibitem{BS2}
Brundan, J., Stroppel, C.: Highest weight categories arising from
Khovanov's diagram algebra II: Koszulity.
Transform. Groups \textbf{15}, 1--45 (2010)

\bibitem{BS3}
Brundan, J., Stroppel, C.: Highest weight categories arising from
Khovanov's diagram algebra III: category \(\mathcal O\).
Represent. Theory \textbf{15}, 170--243 (2011)

\bibitem{BS4}
Brundan, J., Stroppel, C.: Highest weight categories arising from
Khovanov's diagram algebra IV: the general linear supergroup.
J. Eur. Math. Soc. \textbf{14}, 373--419 (2012)

\bibitem{CW}
Cheng, S.-J., Wang, W.: Dualities and Representations of Lie
Superalgebras. Grad. Stud. Math. 144, Amer. Math. Soc.,
Providence, RI (2012)

\bibitem{Cho}
Cho, Y.: Log-concavity of the Duistermaat--Heckman measure for
semifree Hamiltonian \(S^1\)-actions.
Proc. Amer. Math. Soc. \textbf{142}, 2417--2428 (2014)

\bibitem{ES}
Ehrig, M., Stroppel, C.: On the category of finite-dimensional
representations of \(\operatorname{OSp}(r\mid2n)\): Part I.
In: Representation Theory---Current Trends and Perspectives,
EMS Ser. Congr. Rep., Eur. Math. Soc., Z\"urich (2017),
\href{https://doi.org/10.4171/171-1/6}{doi:10.4171/171-1/6}

\bibitem{EST}
Ehrig, M., Stroppel, C., Tubbenhauer, D.: Generic
\(\gl_2\)-foams, web and arc algebras.
\href{https://arxiv.org/abs/1601.08010}{arXiv:1601.08010} (2016)

\bibitem{Fr1}
Frumkin, A.: Contra-variant form on Kac's modules and some series
compositions. Adv. Math. \textbf{115}, 35--48 (1995)

\bibitem{Fr2}
Frumkin, A.: The irreducible characters of the Lie superalgebras
of type \(A(n,m)\) and filtrations of their Kac modules.
Israel J. Math. \textbf{96}, 267--279 (1996)

\bibitem{Kac}
Kac, V.~G.: Representations of classical Lie superalgebras.
In: Differential Geometrical Methods in Mathematical Physics II,
Lecture Notes in Math. 676, Springer, Berlin, 597--626 (1978)

\bibitem{Kh}
Khovanov, M.: Link homology and Frobenius extensions.
Fund. Math. \textbf{190}, 179--190 (2006)

\bibitem{Ku}
K\"ubel, J.: From Jantzen to Andersen filtration via tilting equivalence.
Math. Scand. \textbf{110}, 161--180 (2012)

\bibitem{MR}
Molev, A., Retakh, V.: Quasideterminants and Casimir elements for
the general linear Lie superalgebra.
Int. Math. Res. Not. \textbf{2004}, 611--619 (2004)

\bibitem{So}
Soergel, W.: Andersen filtration and hard Lefschetz.
Geom. Funct. Anal. \textbf{17}, 2066--2089 (2008)

\bibitem{Stan}
Stanley, R.~P.: Smith normal form in combinatorics.
J. Combin. Theory Ser. A \textbf{144}, 476--495 (2016)

\bibitem{SZ1}
Su, Y., Zhang, R.~B.: Generalised Jantzen filtration of Lie superalgebras I.
J. Eur. Math. Soc. \textbf{14}, 1103--1133 (2012)

\bibitem{TW}
Tolman, S., Weitsman, J.: On semifree symplectic circle actions
with isolated fixed points. Topology \textbf{39}, 299--309 (2000)

\bibitem{Wi}
Williamson, G.: Local Hodge theory of Soergel bimodules.
Acta Math. \textbf{217}, 341--404 (2016)

\end{thebibliography}
\end{document}